\documentclass[twocolumn]{autart}    

\usepackage{amsmath} 
\usepackage{amssymb}  

\usepackage[T1]{fontenc}
\usepackage{lmodern} 

\usepackage{color}
\usepackage{graphicx}

\newenvironment{proof}{\emph{Proof.}}{\hfill $\square$ \\}

\newtheorem{algo}[thm]{Algorithm}

\newtheorem{example}[thm]{Example}

\renewcommand\labelenumi{(\roman{enumi})}
\renewcommand\theenumi\labelenumi

\begin{document}

\begin{frontmatter}

\title{A Geometric Characterization of Backward-flat Nonlinear Discrete-time Systems} 

\author{Bernd Kolar\corauthref{cor}}\ead{bernd.kolar@jku.at},    
\author{Johannes Schrotshamer}\ead{johannes.schrotshamer@jku.at},  
\author{Markus Sch{\"o}berl}\ead{markus.schoeberl@jku.at}              

\corauth[cor]{Corresponding author.}

\address{Institute of Control Systems, Johannes Kepler University, Linz, Austria}


\begin{abstract}                          

The class of flat discrete-time systems, which can be defined via the existence of a one-to-one correspondence between the system trajectories and the trajectories of a trivial system with the same number of inputs, contains, besides the static feedback linearizable systems, also two further subclasses, which do not have a counterpart in the continuous-time case. Forward-flat systems possess a flat output such that both the flat output and the corresponding parameterization of the system variables are independent of past values of the trajectories, whereas backward-flat systems possess a flat output such that both the flat output and the parameterization of the system variables are independent of future values. For static feedback linearizability and forward-flatness, computationally efficient tests are already available based on a sequence of involutive distributions or, equivalently, integrable codistributions. Backward-flatness, in contrast, can so far only be checked indirectly and with increased computational effort. The present paper closes this gap and introduces a direct test based on a sequence of integrable codistributions. The results are illustrated by an academic example and the discretized model of a quadrotor.

\end{abstract}

\end{frontmatter}

\section{Introduction}

The concept of flatness has been introduced by Fliess, L{\'e}vine,
Martin and Rouchon in the 1990s for nonlinear continuous-time systems
and can be characterized as the existence of a local one-to-one correspondence
between the system trajectories and the trajectories of a trivial
system, consisting of decoupled integrator chains, with the same number
of inputs (\cite{FliessLevineMartinRouchon:1992}, \cite{FliessLevineMartinRouchon:1995},
\cite{FliessLevineMartinRouchon:1999}). This one-to-one correspondence
is described by two maps: On the one hand the flat output as a function
of the system variables and their time derivatives, and on the other
hand the parameterization of the system variables by the flat output
and its time derivatives. Since flat systems allow an exact linearization
by an endogenous dynamic feedback, flatness does not only simplify
trajectory planning tasks significantly, but also allows a systematic
tracking control design for nonlinear systems. Consequently, the property
of flatness is of high practical relevance with a wide variety of
applications, and has attracted a lot of attention in the control
systems community. Nevertheless, checking the flatness and computing
flat outputs of nonlinear multi-input systems is a highly nontrivial
problem, for which still no complete systematic solution in the form
of verifiable necessary and sufficient conditions exists (see e.g.
\cite{NicolauRespondek:2016}, \cite{NicolauRespondek:2017}, or \cite{GstottnerKolarSchoberl:2021b}).

Applying flatness-based methods to discrete-time systems is relevant
both for systems that are inherently defined on a discrete time grid
as well as for discretized continuous-time systems, which naturally
arise when taking into account the discrete-time nature of digital
control circuits. Furthermore, a discrete-time approach can also be
favorable for a combination with data-based methods, see e.g. \cite{AlsaltiBerberichLopezAllgoewerMueller:2021}
or \cite{EckerSchoeberl:2023}. Like in the continuous-time case,
discrete-time flatness can be characterized via the existence of a
local one-to-one correspondence between the system trajectories and
the trajectories of a (discrete-time) trivial system, consisting of
shift chains, with the same number of inputs. This one-to-one correspondence
is again described by two maps: On the one hand the flat output as
a function of the system variables and their future and past values,
and on the other hand the parameterization of the system variables
by the flat output and its future and past values (\cite{DiwoldKolarSchoberl:2020},
\cite{GuillotMillerioux:2020}). With the distinction between future
and past values, in addition to the static feedback linearizable systems
two further subclasses of flat discrete-time systems can be defined,
which do not have a counterpart in the continuous-time case: On the
one hand the forward-flat systems, where the maps describing the one-to-one
correspondence are independent of past values of the trajectories
(considered e.g. in \cite{KaldmaeKotta:2013}, \cite{Sira-RamirezAgrawal:2004},
or \cite{KolarKaldmaeSchoberlKottaSchlacher:2016}), and on the other
hand the backward-flat systems, where the maps describing the one-to-one
correspondence are independent of future values of the trajectories
(\cite{SchrotshamerKolarSchoberl:2026}). Regarding the design of
a flatness-based tracking control (see e.g. \cite{KolarDiwoldGstottnerSchoberl:2024}
for the discrete-time case), an interesting difference between forward-
and backward-flat outputs is that in the former case the control law
is independent of past values of the reference trajectory, whereas
in the latter case it is independent of future values.

While for the general discrete-time flatness problem there do not
exist verifiable necessary and sufficient conditions just like in
the continuous-time case (see \cite{Kaldmae:2021} for an approach
towards such conditions, where the main difficulty is besides the
computational complexity in particular the non-uniqueness of the computations),
for the subclasses of forward- and backward-flat systems the situation
is different. For forward-flatness, necessary and sufficient conditions
based on a sequence of involutive distributions, which is a generalization
of the sequence of the static feedback linearization test of \cite{Grizzle:1986},
have been derived in \cite{KolarDiwoldSchoberl:2019}. Moreover, in
\cite{KolarSchrotshamerSchoberl:2025} also dual conditions based
on a sequence of integrable codistributions have been derived, which
can be interpreted in some sense as a differential-geometric generalization
of the (algebraic) static feedback linearization conditions based
on 1-forms in \cite{Aranda-BricaireKottaMoog:1996}. Regarding backward-flatness,
it has been shown recently in \cite{SchrotshamerKolarSchoberl:2026-2}
that a discrete-time system is backward-flat if and only if a certain
associated system is forward-flat. Thus, via this associated system
and the existing forward-flatness conditions, backward-flatness can
already be checked indirectly. However, a direct test for backward-flatness
based on the original system is so far not available. The present
paper closes this gap and derives necessary and sufficient conditions
for backward-flatness based on a sequence of integrable codistributions,
i.e., the counterpart to the forward-flatness conditions of \cite{KolarSchrotshamerSchoberl:2025}.
Compared to the indirect approach of \cite{SchrotshamerKolarSchoberl:2026-2},
this is not only of theoretical interest but also advantageous from
a computational point of view, since the associated system has to
be determined via an application of the inverse function theorem,
which does not guarantee the existence of a closed-form solution.
The calculation of the proposed sequence of codistributions, in contrast,
requires only a repeated intersection of codistributions, computation
of Lie derivatives, and application of the forward-shift operator,
which allows to check the existence of a backward-flat output in a
computationally straightforward way that is well suited for an implementation
in a computer algebra program. Besides the fact that a backward-flat
output which is obtained from the proposed sequence is independent
not only of future but also of past values of the system variables,
it is also shown that the length of the sequence determines a bound
for the maximal order of the backward-shifts in the parameterization
of the system variables. Furthermore, a computationally efficient
method for the calculation of such a backward-flat output is proposed.

The paper is organized as follows: First, Section \ref{sec:Preliminaries}
provides an overview of basic differential-geometric concepts that
are used throughout the paper. Subsequently, Section \ref{sec:Discrete-time-Systems}
recapitulates the general flatness concept for discrete-time systems
as well as the special cases of forward- and backward-flatness. In
Section \ref{sec:Test-Backward-Flatness} a sequence of codistributions
is introduced, and it is shown how it is related to repeated system
decompositions by means of coordinate transformations. Based on this
sequence, necessary and sufficient conditions for backward-flatness
are derived, and the systematic calculation of flat outputs and the
corresponding parameterization of the system variables is discussed.
Finally, Section \ref{sec:Examples} illustrates the presented results
by an academic and a practical example.

\section{\protect\label{sec:Preliminaries}Differential-geometric Preliminaries
and Invariance}

The employed differential-geometric concepts and the notation used
throughout the paper are essentially the same as in \cite{KolarSchrotshamerSchoberl:2025}.
To facilitate reading, the following section provides a brief overview.
Furthermore, some important properties regarding the invariance of
distributions and codistributions are summarized. A detailed introduction
to differential-geometric concepts with a focus on nonlinear control
applications can be found e.g. in \cite{NijmeijervanderSchaft:1990}
or \cite{Sastry:1999}. For a general introduction to differential
geometry see e.g. \cite{Boothby:1986} or \cite{Lee:2012}.

\subsection{Differential-geometric Preliminaries and Notation}

Given an $n$-dimensional manifold $\mathcal{M}$ with local coordinates
$x^{1},\ldots,x^{n}$, a vector field has the form $v=v^{i}(x)\partial_{x^{i}}$,
with basis vector fields $\partial_{x^{i}}$, $i=1,\ldots,n$ and
smooth functions $v^{i}(x)$, $i=1,\ldots,n$. The dual object of
a vector field is a 1-form $\omega=\omega_{i}(x)\mathrm{d}x^{i}$,
with differentials $\mathrm{d}x^{i}$, $i=1,\ldots,n$ and smooth
functions $\omega_{i}(x)$, $i=1,\ldots,n$. The contraction (interior
product) of a vector field and a 1-form is defined by $v\rfloor\omega=v^{i}(x)\omega_{i}(x)$
and yields a scalar function. To keep formulas short and readable,
here and throughout the paper the Einstein summation convention is
applied, i.e., the summation symbol is omitted when the index range
is clear from the context. The Lie derivative of a smooth function
$f(x)$ along a vector field $v$ is defined as $L_{v}f=v^{i}(x)\partial_{x^{i}}f(x)$,
and describes the change of $f$ when following the flow generated
by $v$. Based on the same idea, the Lie derivative of a vector field
$w$ along a vector field $v$ is given by the Lie bracket $[v,w]$,
and the Lie derivative of a 1-form $\omega$ is given by $L_{v}\omega=(L_{v}\omega_{i})\mathrm{d}x^{i}+\omega_{i}(\mathrm{d}L_{v}x^{i})=(v^{k}\partial_{x^{k}}\omega_{i})\mathrm{d}x^{i}+\omega_{i}\mathrm{d}v^{i}$,
with $\mathrm{d}$ denoting the exterior derivative. The latter maps
a 0-form (function) $f$ to the 1-form $\mathrm{d}f$, and more generally
a $k$-form $\alpha$ to the $(k+1)$-form $\mathrm{d}\alpha$. The
contraction between a vector field and a $k$-form $\alpha$ is denoted
like for a 1-form by $v\rfloor\alpha$, and yields a $(k-1)$-form.
The wedge product (exterior product) of differential forms is denoted
by the symbol $\wedge$ and maps a $k$-form $\alpha$ and a $p$-form
$\beta$ to the $(k+p)$-form $\alpha\wedge\beta$. It has the property
that a $k$-form $\omega^{1}\wedge\ldots\wedge\omega^{k}$ is nonzero
if and only if the 1-forms $\omega^{1},\ldots,\omega^{k}$ are linearly
independent.

Based on vector fields and 1-forms, distributions and codistributions
can be defined. If $v_{1},\ldots,v_{d}$ with some $d$ is a set of
linearly independent vector fields, then $D=\mathrm{span}\{v_{1},\ldots,v_{d}\}$
is a $d$-dimensional distribution on the $n$-dimensional manifold
$\mathcal{M}$, where span denotes the span over the ring of smooth
functions $C^{\infty}(\mathcal{M})$. Analogously, given a set of
linearly independent 1-forms $\omega^{1},\ldots,\omega^{p}$, $P=\mathrm{span}\{\omega^{1},\ldots,\omega^{p}\}$
is a $p$-dimensional codistribution. The annihilator $P^{\perp}$
of $P$ is the $(n-p)$-dimensional distribution consisting of all
vector fields $v$ that meet $v\rfloor\omega=0$ for all $\omega\in P$.
Conversely, the annihilator $D^{\perp}$ of $D$ is the $(n-d$)-dimensional
codistribution consisting of all 1-forms $\omega$ that meet $v\rfloor\omega=0$
for all $v\in D$. A distribution $D=\mathrm{span}\{v_{1},\ldots,v_{d}\}$
is called involutive if $[v_{i},v_{j}]\in D$ for all $i,j\in\{1,\ldots,d\}$.
The Frobenius theorem (version for distributions, see e.g. \cite{NijmeijervanderSchaft:1990})
then guarantees the existence of a transformation $\bar{x}=\Phi(x)$
such that locally $D=\mathrm{span}\{\partial_{\bar{x}^{1}},\ldots,\partial_{\bar{x}^{d}}\}$,
and in these coordinates $D$ is said to be straightened out. The
involutivity allows to construct a basis for $D$ which consists of
vector fields $\bar{v}_{1},\ldots,\bar{v}_{d}$ where all pairwise
Lie brackets $[\bar{v}_{i},\bar{v}_{j}]$ vanish, and subsequently
the flow-box theorem (see e.g. \cite{NijmeijervanderSchaft:1990})
can be applied to straighten out these vector fields simultaneously
by a coordinate transformation such that $\bar{v}_{i}=\partial_{\bar{x}^{i}}$
for $i=1,\ldots,d$. Similarly, a $p$-dimensional codistribution
$P=\mathrm{span}\{\omega^{1},\ldots,\omega^{p}\}$ is called integrable
if $\mathrm{d}\omega^{i}\wedge\omega^{1}\wedge\ldots\wedge\omega^{p}=0$
for all $i=1,\ldots,p$. According to the Frobenius theorem (version
for codistributions, see e.g. \cite{Sastry:1999}), in this case there
exist functions $f^{1}(x),\ldots,f^{p}(x)$ such that locally $P=\mathrm{span}\{\mathrm{d}f^{1},\ldots,\mathrm{d}f^{p}\}$.
Since the differentials $\mathrm{d}f^{1},\ldots,\mathrm{d}f^{p}$
are linearly independent, local coordinates $\bar{x}^{i}=f^{i}$,
$i=1,\ldots,p$ can be introduced, and the codistribution $P=\mathrm{span}\{\mathrm{d}\bar{x}^{1},\ldots,\mathrm{d}\bar{x}^{p}\}$
is again said to be straightened out. It is important to emphasize
that throughout the paper we assume that the dimensions of the considered
distributions and codistributions are locally constant. Likewise,
we also assume that the ranks of the considered Jacobian matrices
are locally constant. Regarding notation, it should also be noted
that the subset symbol $\subset$ is used in the sense that it includes
equality.

For the analysis of discrete-time systems, forward- and backward-shifts
of the system variables, corresponding to future and past values,
play a key role. While one-fold forward- and backward-shifts can be
indicated by superscripts $+$ and $-$, for higher-order shifts we
use subscripts in brackets. For instance, with $\alpha\in\mathbb{Z}$,
the $\alpha$-th forward- or backward-shift of a component $y^{j}$
of an $m$-dimensional flat output $y=(y^{1},\ldots,y^{m})$ is denoted
by $y_{[\alpha]}^{j}$, and $y_{[\alpha]}=(y_{[\alpha]}^{1},\ldots,y_{[\alpha]}^{m})$.
Shifts of different orders  for the individual components are represented
compactly by multi-indices in the form
\[
y_{[A]}=(y_{[a_{1}]}^{1},\ldots,y_{[a_{m}]}^{m})
\]
with $A=(a_{1},\ldots,a_{m})$. If $B=(b_{1},\ldots,b_{m})$ is a
second multi-index such that $A\leq B$, i.e., $a_{j}\leq b_{j}$
for all $j=1,\ldots,m$, then
\[
y_{[A,B]}=(y_{[a_{1},b_{1}]}^{1},\ldots,y_{[a_{m},b_{m}]}^{m})
\]
with $y_{[a_{j},b_{j}]}^{j}=(y_{[a_{j}]}^{j},\ldots,y_{[b_{j}]}^{j})$.
For $a_{j}>b_{j}$, $y_{[a_{j},b_{j}]}^{j}$ is defined as empty.
The addition and subtraction of multi-indices are performed componentwise,
and the addition and subtraction of a scalar $c$ are defined by $A\pm c=(a_{1}\pm c,\ldots,a_{m}\pm c)$.

\subsection{Invariant Distributions and Codistributions}

The concept of invariant distributions and codistributions is well-known
in control theory and applied e.g. for the analysis of controllability
and observability properties of nonlinear continuous-time systems
(see e.g. \cite{NijmeijervanderSchaft:1990}). Like the test for forward-flatness
in \cite{KolarSchrotshamerSchoberl:2025}, the proposed necessary
and sufficient conditions for backward-flatness that we derive in
Section \ref{sec:Test-Backward-Flatness} are also based on invariant
codistributions. A $p$-dimensional codistribution $P=\mathrm{span}\{\omega^{1},\ldots,\omega^{p}\}$
is called invariant w.r.t. a vector field $v$ if $L_{v}\omega\in P$
for all 1-forms $\omega\in P$, which is also abbreviated as $L_{v}P\subset P$,
see e.g. \cite{NijmeijervanderSchaft:1990}. For our application,
invariance is needed not only w.r.t. a single vector field but w.r.t.
a distribution $D$ with $D\rfloor P=0$. Given such a $d$-dimensional
distribution $D=\mathrm{span}\{v_{1},\ldots,v_{d}\}$, $P$ is called
invariant if $L_{v}\omega\in P$ for all 1-forms $\omega\in P$ and
vector fields $v\in D$. This is the case if and only if
\[
L_{v_{i}}\omega^{j}\in P\,,\quad i=1,\ldots,d\,,\,j=1,\ldots,p
\]
for arbitrary bases $\{v_{1},\ldots,v_{d}\}$ of $D$ and $\{\omega^{1},\ldots,\omega^{p}\}$
of $P$. As an immediate consequence, also all higher-order (including
mixed) Lie derivatives of 1-forms $\omega\in P$ w.r.t. vector fields
$v\in D$ are then contained in $P$. Furthermore, a codistribution
$P$ is invariant if and only if its annihilator $P^{\perp}$ is invariant.
For a distribution $\Delta$, the condition regarding invariance w.r.t.
a vector field $v$ is given by $[v,\Delta]\subset\Delta$, which
can be generalized to the condition $[D,\Delta]\subset\Delta$ for
invariance w.r.t. a distribution $D\subset\Delta$ (with $\Delta=P^{\perp}$,
$D\rfloor P=0$ implies $D\subset P^{\perp}=\Delta$).

Given a codistribution $P$ which is not invariant w.r.t. a vector
field $v$ or more generally w.r.t. a distribution $D$, there exists
a unique smallest invariant codistribution which contains $P$. The
following proposition summarizes some further technical results from
Section 4 of \cite{KolarSchrotshamerSchoberl:2025}, where also the
corresponding proofs can be found.
\begin{prop}
\label{prop:Invariance_summarized}Consider a $p$-dimensional codistribution
$P=\mathrm{span}\{\omega^{1},\ldots,\omega^{p}\}$ and a $d$-dimensional
involutive distribution $D=\mathrm{span}\{v_{1},\ldots,v_{d}\}$ that
are defined on an $n$-dimensional manifold and meet $D\rfloor P=0$.
Then the following holds.
\begin{enumerate}
\item \label{enu:Invariance_summarized_1}There exists a unique smallest
codistribution $\hat{P}$ which contains $P$ and is invariant w.r.t.
$D$.
\item \label{enu:Invariance_summarized_2}The codistribution $\hat{P}$
has a basis consisting of the 1-forms $\omega^{1},\ldots,\omega^{p}$
and a selection of their Lie derivatives w.r.t. the vector fields
$v_{1},\ldots,v_{d}$ up to a maximal order of $k\leq n-p$, including
mixed Lie derivatives.
\item \label{enu:Invariance_summarized_3}The codistribution $\hat{P}$
meets $D\rfloor\hat{P}=0$.
\item \label{enu:Invariance_summarized_4}The distribution $D$ is contained
in the Cauchy-characteristic distribution of $\hat{P}$, i.e., $D\subset\mathcal{C}(\hat{P})$.
Thus, after performing a coordinate transformation $\bar{x}=\Phi(x)$
such that $D=\mathrm{span}\{\partial_{\bar{x}^{1}},\ldots,\partial_{\bar{x}^{d}}\}$,
there exists a basis for $\hat{P}$ which is independent of $\bar{x}^{1},\ldots,\bar{x}^{d}$.
\end{enumerate}
\end{prop}

\section{\protect\label{sec:Discrete-time-Systems}Discrete-time Systems and
Flatness}

In this contribution, we consider nonlinear time-invariant discrete-time
systems of the form
\begin{equation}
x^{i,+}=f^{i}(x,u)\,,\quad i=1,\dots,n\label{eq:sys}
\end{equation}
with $\dim(x)=n$, $\dim(u)=m$, and smooth functions $f^{i}(x,u)$
that satisfy the submersivity condition
\begin{equation}
\mathrm{rank}(\partial_{(x,u)}f)=n\,,\label{eq:submersivity}
\end{equation}
which is a common assumption in the discrete-time literature and necessary
e.g. for accessibility. The submersivity (\ref{eq:submersivity})
ensures the existence of $m$ functions $g(x,u)$ such that the map
\begin{equation}
\begin{array}{ccc}
x^{+} & = & f(x,u)\\
\zeta & = & g(x,u)
\end{array}\label{eq:sys_ext}
\end{equation}
has a regular Jacobian matrix, and is hence a local diffeomorphism
with an inverse of the form
\begin{equation}
\begin{array}{ccl}
x & = & \psi_{x}(x^{+},\zeta)\\
u & = & \psi_{u}(x^{+},\zeta)\,.
\end{array}\label{eq:sys_ext_inverse}
\end{equation}
If the $n$-dimensional state $x$ of the system is known at the present
time step, then its future values, also referred to as forward-shifts,
can be computed from the $m$-dimensional input $u$ and its future
values $u_{[1]},u_{[2]},\ldots$ by a repeated application of the
system equations (\ref{eq:sys}). Likewise, its past values, also
referred to as backward-shifts, can be computed from past values $\ldots,\zeta_{[-2]},\zeta_{[-1]}$
of the $m$ functions $\zeta=g(x,u)$ by a repeated application of
(\ref{eq:sys_ext_inverse}). Thus, system trajectories can be identified
with points of a space with coordinates $(\ldots,\zeta_{[-1]},x,u,u_{[1]},u_{[2]},\ldots)$.
If $h$ is a function defined on this space, i.e., a function of the
system trajectories, its future values can be determined by a repeated
application $\delta^{\beta}$ of the forward-shift operator
\begin{multline}
\delta(h(\dots,\zeta_{[-2]},\zeta_{[-1]},x,u,u_{[1]},\dots))=\\
h(\dots,\zeta_{[-1]},g(x,u),f(x,u),u_{[1]},u_{[2]},\dots)\,.\label{eq:forward_shift_operator}
\end{multline}
Likewise, its past values can be determined by a repeated application
$\delta^{-\beta}$ of the backward-shift operator
\begin{multline}
\delta^{-1}(h(\dots,\zeta_{[-1]},x,u,u_{[1]},u_{[2]},\dots))=\\
h(\dots,\zeta_{[-2]},\psi_{x}(x,\zeta_{[-1]}),\psi_{u}(x,\zeta_{[-1]}),u,u_{[1]},\dots)\,,\label{eq:backward_shift_operator}
\end{multline}
with the maps $\psi_{x}$ and $\psi_{u}$ according to (\ref{eq:sys_ext_inverse}).
The shift operators can also be applied to 1-forms in a straightforward
way by shifting both their coefficients and differentials. Since codistributions
are spanned by 1-forms, also the application of the shift operators
to codistributions follows immediately.

Before formally introducing flatness, it is important to emphasize
that all our results are local since we apply the inverse- and the
implicit function theorem as well as the Frobenius theorem, which
only allow local results. Thus, like e.g. \cite{Grizzle:1986} for
the closely related discrete-time static feedback linearization problem,
we consider discrete-time flatness in a sufficiently small neighborhood
of an equilibrium $(x_{0},u_{0})$ of the system (\ref{eq:sys}).
Because of $x_{0}=f(x_{0},u_{0})$ and the assumption that the functions
$f(x,u)$ are smooth and hence continuous, it can then be guaranteed
that the system trajectories stay within the regions of validity of
the coordinate transformations derived by the above-mentioned theorems
(see also \cite{NijmeijervanderSchaft:1990} or \cite{Kotta:1995}).
\begin{defn}
\label{def:flatness}The system (\ref{eq:sys}) is said to be flat
around an equilibrium $(x_{0},u_{0})$, if the $n+m$ coordinate functions
$x$ and $u$ can be expressed locally by an $m$-tuple of functions
\begin{equation}
y^{j}=\varphi^{j}(\zeta_{[-Q_{1},-1]},x,u,u_{[1,Q_{2}]})\,,\quad j=1,\ldots,m\,,\label{eq:flat_output}
\end{equation}
called a flat output, and its backward- and forward-shifts up to some
finite orders, i.e.,
\begin{equation}
\begin{array}{cclcl}
x^{i} & = & F_{x}^{i}(y_{[-R_{1},R_{2}-1]})\,, & \quad & i=1,\ldots,n\\
u^{j} & = & F_{u}^{j}(y_{[-R_{1},R_{2}]})\,, & \quad & j=1,\ldots,m\,.
\end{array}\label{eq:flat_param}
\end{equation}
\end{defn}

The maps (\ref{eq:flat_output}) and (\ref{eq:flat_param}) describe
the one-to-one correspondence between the trajectories of the system
(\ref{eq:sys}) and a trivial system corresponding to the flat output
$y$, whose trajectories are not restricted by any difference equation
and hence arbitrary. As shown in \cite{DiwoldKolarSchoberl:2020},
for a given flat output the map (\ref{eq:flat_param}) is unique and
a submersion, i.e., its Jacobian matrix has linearly independent rows.
Obviously, such a one-to-one correspondence between the trajectories
can only exist if the number of components of the flat output is equal
to the degree of underdetermination of the system (\ref{eq:sys}),
which is given by the number of components of its input. Thus, $\dim(y)=\dim(u)=m$.
With the forward-shift operator $\delta_{y}$ for the trivial system,
which acts on a function $h(\dots,y_{[-1]},y,y_{[1]},\dots)$ according
to the rule
\begin{equation}
\delta_{y}(h(\dots,y_{[-1]},y,y_{[1]},\dots))=h(\dots,y,y_{[1]},y_{[2]},\dots)\,,\label{eq:forward_shift_operator_y}
\end{equation}
the fact that (\ref{eq:flat_param}) maps trajectories of the flat
output, which are not restricted by any difference equation, to trajectories
that satisfy the system equations (\ref{eq:sys}), can be written
as
\[
\delta_{y}(F_{x}^{i})=f^{i}(F_{x},F_{u})\,,\quad i=1,\dots,n\,.
\]
An evaluation of this important identity also shows immediately that
the parameterization $F_{x}$ of the state variables in (\ref{eq:flat_param})
is necessarily independent of the highest forward-shifts $y_{[R_{2}]}$
that are present in the parameterization $F_{u}$ of the input.
\begin{rem}
It should be noted that a different choice of the functions $g(x,u)$
in (\ref{eq:sys_ext}) does not affect the flatness of a system. The
representation (\ref{eq:flat_output}) of a given flat output may
change, but the parameterization (\ref{eq:flat_param}) is not affected.
With $Q_{1}=(q_{1,1},\ldots,q_{1,m})$, also the maximal order $\max\{q_{1,1},\ldots,q_{1,m}\}$
of the backward-shifts is preserved, and $Q_{2}=(q_{2,1},\ldots,q_{2,m})$
is preserved even componentwise.
\end{rem}

In addition to the static feedback linearizable systems, which possess
outputs (\ref{eq:flat_output}) such that (\ref{eq:flat_param}) is
not only a submersion but a diffeomorphism, and can hence be transformed
into a discrete-time Brunovsky normal form, there exist two further
important subclasses of flat discrete-time systems. The subclass of
forward-flat systems consists of those systems that possess a flat
output such that both (\ref{eq:flat_output}) and the corresponding
parameterization (\ref{eq:flat_param}) are independent of backward-shifts.
\begin{defn}
\label{def:forward-flatness}The system (\ref{eq:sys}) is said to
be forward-flat around an equilibrium $(x_{0},u_{0})$, if the $n+m$
coordinate functions $x$ and $u$ can be expressed locally by an
$m$-tuple of functions
\[
y^{j}=\varphi^{j}(x,u,u_{[1,Q_{2}]})\,,\quad j=1,\ldots,m\,,
\]
called a forward-flat output, and its forward-shifts up to some finite
orders, i.e.,
\[
\begin{array}{cclcl}
x^{i} & = & F_{x}^{i}(y_{[0,R_{2}-1]})\,, & \quad & i=1,\ldots,n\\
u^{j} & = & F_{u}^{j}(y_{[0,R_{2}]})\,, & \quad & j=1,\ldots,m\,.
\end{array}
\]
\end{defn}

Accordingly, the subclass of backward-flat systems consists of those
systems that possess a flat output such that both (\ref{eq:flat_output})
and the corresponding parameterization (\ref{eq:flat_param}) are
independent of forward-shifts.
\begin{defn}
\label{def:backward-flatness}The system (\ref{eq:sys}) is said to
be backward-flat around an equilibrium $(x_{0},u_{0})$, if the $n+m$
coordinate functions $x$ and $u$ can be expressed locally by an
$m$-tuple of functions
\begin{equation}
y^{j}=\varphi^{j}(\zeta_{[-Q_{1},-1]},x,u)\,,\quad j=1,\ldots,m\,,\label{eq:backward-flat_output}
\end{equation}
called a backward-flat output, and its backward-shifts up to some
finite orders, i.e.,
\begin{equation}
\begin{array}{cclcl}
x^{i} & = & F_{x}^{i}(y_{[-R_{1},-1]})\,, & \quad & i=1,\ldots,n\\
u^{j} & = & F_{u}^{j}(y_{[-R_{1},0]})\,, & \quad & j=1,\ldots,m\,.
\end{array}\label{eq:backward-flat_param}
\end{equation}
\end{defn}

Since flat systems possess infinitely many different flat outputs
(e.g. a shift of a flat output is again a flat output, which can be
useful for instance in engineering applications, when a flat output
with a particular physical meaning is preferred), a system can be
forward-flat and backward-flat at the same time. This applies especially
to all static feedback linearizable systems, which follows immediately
from their representation in Brunovsky normal form: A forward-flat
output is given by the topmost entries of the shift chains of the
discrete-time Brunovsky normal form, whereas a backward-flat output
is given by the inputs of the shift chains.
\begin{example}
Consider a single-input system (\ref{eq:sys}) which is static feedback
linearizable and can thus be transformed by a state transformation
$\bar{x}=\Phi_{x}(x)$ and an input transformation $\bar{u}=\Phi_{u}(x,u)$
into a discrete-time Brunovsky normal form
\[
\begin{array}{ccl}
\bar{x}^{1,+} & = & \bar{x}^{2}\\
 & \vdots\\
\bar{x}^{n,+} & = & \bar{u}\,.
\end{array}
\]
Obviously, $y=\bar{x}^{1}$ is a forward-flat output according to
Definition \ref{def:forward-flatness}, whereas $y=\bar{u}$ meets
the conditions of a backward-flat output according to Definition \ref{def:backward-flatness}.
\end{example}

\begin{figure}

\centering{}\includegraphics[width=0.8\columnwidth]{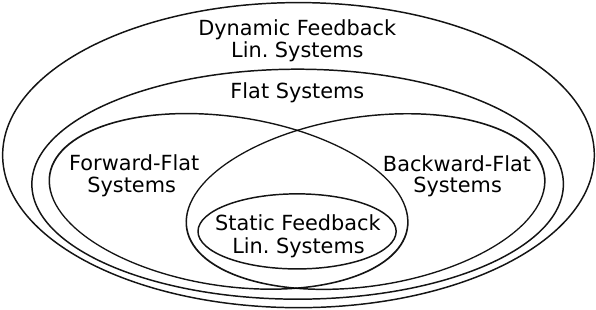}\caption{\protect\label{fig:Venn-Diagram}Relation between dynamic feedback
linearization, flatness with its subclasses, and static feedback linearization.}
\end{figure}

Figure \ref{fig:Venn-Diagram} shows the relations between the general
dynamic feedback linearization problem, flatness with its subclasses,
and the static feedback linearization problem, with the latter being
the most restrictive case.

\section{\protect\label{sec:Test-Backward-Flatness}Geometric Characterization
of Backward-flat Systems}

The following section with our main results is divided into four parts.
First, in Subsection \ref{subsec:TriangularSystemDecomposition} we
introduce a triangular system decomposition with the property that
the complete system is backward-flat if and only if a subsystem is
backward-flat. Subsequently, in Subsection \ref{subsec:SequenceCodistributions}
we introduce a certain sequence of codistributions and discuss its
properties, before we show in Subsection \ref{subsec:RepeatedSystemDecompositionsBackwardFlatness}
how it is related to repeated system decompositions and gives rise
to necessary and sufficient conditions for backward-flatness. Finally,
Subsection \ref{subsec:CalculationOfBackwardFlatOutputs} addresses
the calculation of backward-flat outputs.

\subsection{\protect\label{subsec:TriangularSystemDecomposition}Coordinate Transformations
and a Triangular System Decomposition}

In \cite{KolarSchoberlDiwold:2019}, it has been shown that forward-flat
systems allow a transformation into a triangular form such that the
complete system is forward-flat if and only if a subsystem is forward-flat
-- the essential property, on which the systematic tests for forward-flatness,
whether formulated in terms of a sequence of distributions as in \cite{KolarDiwoldSchoberl:2019}
or a sequence of codistributions as in \cite{KolarSchrotshamerSchoberl:2025},
are based. In the following, an analogous triangular form for backward-flatness
is introduced. The proof that indeed every backward-flat system allows
such a decomposition is provided later in Subsection \ref{subsec:RepeatedSystemDecompositionsBackwardFlatness}.
First, to reveal the triangular structure of backward-flat systems,
it is advantageous to apply a coordinate transformation
\begin{equation}
\begin{array}{ccc}
\theta & = & f(x,u)\\
\zeta & = & g(x,u)
\end{array}\label{eq:theta_zeta_coordinates}
\end{equation}
with inverse\begin{subequations}\label{eq:coord_transformation_psi}
\begin{align}
x & =\psi_{x}(\theta,\zeta)\label{eq:psi_x}\\
u & =\psi_{u}(\theta,\zeta)\label{eq:psi_u}
\end{align}
\end{subequations}(cf. (\ref{eq:sys_ext}) and (\ref{eq:sys_ext_inverse}))
to the system equations (\ref{eq:sys}). The result is an implicit
system representation of the form
\begin{equation}
\psi_{x}^{i}(\theta^{+},\zeta^{+})=\theta^{i}\,,\quad i=1,\dots,n\,,\label{eq:sys_backward+}
\end{equation}
where in contrast to (\ref{eq:sys}) instead of the left-hand side
now the right-hand side consists of single variables. With a backward-shift,
(\ref{eq:sys_backward+}) can also be written as
\begin{equation}
\psi_{x}^{i}(\theta,\zeta)=\theta^{i,-}\,,\quad i=1,\dots,n\,,\label{eq:sys_backward-}
\end{equation}
which can be interpreted as a state representation for a reversed
time direction, with state $\theta$ and input $\zeta$. In these
coordinates, a backward-flat output (\ref{eq:backward-flat_output})
according to Definition \ref{def:backward-flatness} has the form
\begin{equation}
y^{j}=\varphi^{j}(\zeta_{[-Q_{1},-1]},\zeta,\theta)\,,\quad j=1,\ldots,m\,,\label{eq:backward-flat_output_theta_zeta}
\end{equation}
and the corresponding parameterization of the system variables $\theta$
and $\zeta$ is given by
\begin{equation}
\begin{array}{cclcl}
\theta^{i} & = & F_{\theta}^{i}(y_{[-R_{1}+1,0]})\,, & \quad & i=1,\ldots,n\\
\zeta^{j} & = & F_{\zeta}^{j}(y_{[-R_{1},0]})\,, & \quad & j=1,\ldots,m\,.
\end{array}\label{eq:backward-flat_param_theta_zeta}
\end{equation}
The fact that $F_{\theta}$ is independent of the highest backward-shifts
$y_{[-R_{1}]}$ is a consequence of $\theta=f(x,u)=\delta(x)$ and
the corresponding relation $F_{\theta}=\delta_{y}(F_{x})$.
\begin{rem}
\label{rem:flatness_and_coordinate_transformations}It is important
to emphasize that regular coordinate transformations -- no matter
whether they preserve a state representation (\ref{eq:sys}) or not
-- do not affect the flatness of a system. Obviously, the existence
of the required one-to-one correspondence between the system trajectories
and the trajectories of a trivial system does not depend on the choice
of coordinates. However, coordinate transformations may be used to
eliminate redundant variables that are not needed to represent the
system equations, like redundant inputs of a system (\ref{eq:sys})
in the case $\mathrm{rank}(\partial_{u}f)<m$. If after such a transformation
the system is considered on a smaller coordinate space, the degree
of underdetermination, and consequently also the number of components
of a flat output, is reduced.
\end{rem}

In Subsection \ref{subsec:RepeatedSystemDecompositionsBackwardFlatness},
it will be shown that for backward-flat systems (\ref{eq:sys_backward-})
there exists a coordinate transformation\begin{subequations}\label{eq:decomposition_coord_transformation}
\begin{align}
(\bar{\theta}_{1},\bar{\theta}_{2})=\:\: & \Phi_{\theta}(\theta)\label{eq:decomposition_state_transformation}\\
(\bar{\zeta}_{1},\bar{\zeta}_{2})=\:\: & \Phi_{\zeta}(\theta,\zeta)\label{eq:decompostion_input_transformation}
\end{align}
\end{subequations} into the form\begin{subequations}
\label{eq:basic_decomposition_backward-flat}
\begin{align}
\psi_{\bar{x}_{1}}(\bar{\theta}_{1},\bar{\theta}_{2},\bar{\zeta}_{1},\bar{\zeta}_{2}) & =\bar{\theta}_{1}^{-}\label{eq:decomposition_feedback}\\
\psi_{\bar{x}_{2}}(\bar{\theta}_{1},\bar{\theta}_{2},\bar{\zeta}_{2}) & =\bar{\theta}_{2}^{-}\label{eq:decomposition_subsystem}
\end{align}
\end{subequations} with $\dim(\bar{\theta}_{1})\geq1$ and $\mathrm{rank}(\partial_{\bar{\zeta}_{1}}\psi_{\bar{x}_{1}})=\dim(\bar{\theta}_{1})$.
The transformation (\ref{eq:decomposition_state_transformation})
is a state transformation for the backward state representation (\ref{eq:sys_backward-}),
which induces because of
\[
\bar{x}=\delta^{-1}(\bar{\theta})=\delta^{-1}(\Phi_{\theta}(\theta))=\Phi_{\theta}(\delta^{-1}(\theta))=\Phi_{\theta}(x)
\]
the same state transformation for the state $x$ of (\ref{eq:sys}).
The representation of $\bar{x}$ as a function of $\bar{\theta}$
and $\bar{\zeta}$ is given by
\[
\psi_{\bar{x}}(\bar{\theta},\bar{\zeta})=\Phi_{\theta}(x)\circ\psi_{x}(\theta,\zeta)\circ\hat{\Phi}(\bar{\theta},\bar{\zeta})\,,
\]
with $(\theta,\zeta)=\hat{\Phi}(\bar{\theta},\bar{\zeta})$ denoting
the inverse of (\ref{eq:decomposition_coord_transformation}). Accordingly,
the transformed system equations can be rearranged in the form $\psi_{\bar{x}}(\bar{\theta},\bar{\zeta})=\bar{\theta}^{-}$
such that the state representation is preserved. Regarding backward-flatness,
the triangular form (\ref{eq:basic_decomposition_backward-flat})
has the following properties, which are essential for deriving a systematic
test as well as the calculation of flat outputs.
\begin{lem}
\label{lem:flatness_properties_basic_decomposition}A system of the
form (\ref{eq:basic_decomposition_backward-flat}) with $\mathrm{rank}(\partial_{\bar{\zeta}_{1}}\psi_{\bar{x}_{1}})=\dim(\bar{\theta}_{1})$
is backward-flat if and only if the subsystem (\ref{eq:decomposition_subsystem})
with state $\bar{\theta}_{2}$ and inputs $(\bar{\theta}_{1},\bar{\zeta}_{2})$
is backward-flat. The flat outputs are related as follows:
\begin{enumerate}
\item \label{enu:case_no_redundant_inputs_basic_decomposition}If $\dim(\bar{\zeta}_{1})=\dim(\bar{\theta}_{1})$,
then every backward-flat output $y_{2}$ of (\ref{eq:decomposition_subsystem})
is also a backward-flat output $y$ of (\ref{eq:basic_decomposition_backward-flat}).
\item \label{enu:case_redundant_inputs_basic_decomposition}If $\dim(\bar{\zeta}_{1})>\dim(\bar{\theta}_{1})$,
then the components of $\bar{\zeta}_{1}$ can be split in the form
$\bar{\zeta}_{1}=(\hat{\zeta}_{1},\tilde{\zeta}_{1})$ such that $\mathrm{rank}(\partial_{\hat{\zeta}_{1}}\psi_{\bar{x}_{1}})=\dim(\bar{\theta}_{1})$,
and a backward-flat output of (\ref{eq:basic_decomposition_backward-flat})
is given by $y=(y_{2},\tilde{\zeta}_{1})$.
\end{enumerate}
\end{lem}

\begin{proof}
Because of $\mathrm{rank}(\partial_{\bar{\zeta}_{1}}\psi_{\bar{x}_{1}})=\dim(\bar{\theta}_{1})$,
we can assume without loss of generality that the transformation (\ref{eq:decompostion_input_transformation})
has been chosen such that with $\bar{\zeta}_{1}=(\hat{\zeta}_{1},\tilde{\zeta}_{1})$
the equations (\ref{eq:decomposition_feedback}) are reduced to the
simple form $\hat{\zeta}_{1}=\bar{\theta}_{1}^{-}$, where the input
variables $\tilde{\zeta}_{1}$ do not appear at all. Since the variables
$\hat{\zeta}_{1}$ are just one-fold backward-shifts of the input
variables $\bar{\theta}_{1}$ of the subsystem (\ref{eq:decomposition_subsystem}),
the claims follow then immediately from Definition \ref{def:backward-flatness}
and the fact that adding redundant input variables $\tilde{\zeta}_{1}$
has, besides the dimension of a flat output, no effect on the flatness
of a system (cf. Remark \ref{rem:flatness_and_coordinate_transformations}).
\end{proof}
\begin{rem}
A backward state representation (\ref{eq:sys_backward-}) of a system
(\ref{eq:sys}) with the submersivity condition (\ref{eq:submersivity})
also meets a submersivity condition $\mathrm{rank}(\partial_{(\theta,\zeta)}\psi_{x})=n$.
This follows immediately from the transformation (\ref{eq:psi_x})
and the functional independence of the variables $x$. Conversely,
every system (\ref{eq:sys_backward-}) with $\mathrm{rank}(\partial_{(\theta,\zeta)}\psi_{x})=n$
possesses a submersive forward state representation (\ref{eq:sys}),
which can be obtained by extending (\ref{eq:psi_x}) with a suitable
choice of (\ref{eq:psi_u}) to a local diffeomorphism, and applying
the resulting transformation as well as a forward-shift to the system
equations. Since the submersivity of the system (\ref{eq:basic_decomposition_backward-flat})
implies the submersivity of the subsystem (\ref{eq:decomposition_subsystem}),
also the latter possesses a submersive forward state representation
(\ref{eq:sys}).
\end{rem}

\subsection{\protect\label{subsec:SequenceCodistributions}A Sequence of Codistributions}

In the following, we introduce a sequence of codistributions, which,
as we shall see later, allows to check the backward-flatness of nonlinear
discrete-time systems (\ref{eq:sys}). For a given system the sequence
is uniquely determined, i.e., there occur no degrees of freedom during
the calculations. An extension of the system (\ref{eq:sys}) to a
diffeomorphism (\ref{eq:sys_ext}) is not needed. The calculations
are performed on the $(n+m)$-dimensional state- and input manifold
$\mathcal{X}\times\mathcal{U}$ with coordinates $(x,u)$, and require
only the intersection of codistributions, the calculation of Lie derivatives
for determining the smallest invariant extensions of codistributions
as described in Section \ref{sec:Preliminaries}, and an application
of the forward-shift operator (\ref{eq:forward_shift_operator}).
The sequence can be defined as follows.

\begin{algo}\label{alg:definition_sequence}

Start with $P_{1}=\mathrm{span}\{\mathrm{d}f\}$, and repeat the following
steps for $k\geq1$:\textbf{\vspace{-0.2cm}
}
\begin{enumerate}
\item[\emph{1.}] Compute the intersection $P_{k}\cap\mathrm{span}\{\mathrm{d}x\}$.
\item[\emph{2.}] Determine $P_{k+1}^{-}$ as the smallest codistribution which is
invariant w.r.t. the distribution $\mathrm{span}\{\partial_{u}\}$
and contains the intersection $P_{k}\cap\mathrm{span}\{\mathrm{d}x\}$.\footnote{In case $P_{k}\cap\mathrm{span}\{\mathrm{d}x\}$ is already invariant
w.r.t. $\mathrm{span}\{\partial_{u}\}$, this step is trivial since
then $P_{k+1}^{-}=P_{k}\cap\mathrm{span}\{\mathrm{d}x\}$.}
\item[\emph{3.}] Define $P_{k+1}=\delta(P_{k+1}^{-})$.\textbf{\vspace{-0.1cm}
\vspace{-0.1cm}
}
\end{enumerate}
Stop if $P_{\bar{k}+1}=P_{\bar{k}}$ for some $\bar{k}$.

\end{algo}

The uniqueness of the sequence can be deduced immediately from the
steps of the algorithm. Given $P_{k}$ for some $k\geq1$, the intersection
of Step 1 is obviously unique, and because of Proposition \ref{prop:Invariance_summarized}
with $P=P_{k}\cap\mathrm{span}\{\mathrm{d}x\}$ and $D=\mathrm{span}\{\partial_{u}\}$,
the same is true for the smallest invariant extension $P_{k+1}^{-}$
of Step 2. Since $P_{k+1}^{-}$ is invariant w.r.t. $\mathrm{span}\{\partial_{u}\}$,
it has a basis consisting of 1-forms $\omega_{i}(x)\mathrm{d}x^{i}$
that depend only on the state variables. Thus, with the forward-shift
of Step 3, $P_{k+1}$ has a basis consisting of 1-forms $\omega_{i}(f(x,u))\mathrm{d}f^{i}$,
and is hence a well-defined codistribution on the manifold $\mathcal{X}\times\mathcal{U}$.
Furthermore, the sequence is invariant under coordinate transformations,
and can also be computed for a system representation (\ref{eq:sys_backward-})
with coordinates $(\theta,\zeta)$ in a straightforward way. Because
of (\ref{eq:theta_zeta_coordinates}) the first codistribution is
then given by $P_{1}=\mathrm{span}\{\mathrm{d}\theta\}$, the intersection
with $\mathrm{span}\{\mathrm{d}x\}$ in Step 1 becomes an intersection
with $\mathrm{span}\{\mathrm{d}\psi_{x}\}$ due to (\ref{eq:psi_x}),
and the distribution $\mathrm{span}\{\partial_{u}\}$ of Step 2 can
be written as $\mathrm{span}\{\mathrm{d}\psi_{x}\}^{\perp}$, i.e.,
as the annihilator of $\mathrm{span}\{\mathrm{d}\psi_{x}\}$. In these
coordinates, $P_{k+1}^{-}$ has a basis consisting of 1-forms $\omega_{i}(\psi_{x}(\theta,\zeta))\mathrm{d}\psi_{x}^{i}$,
and with the forward-shift of Step 3, $P_{k+1}$ has a basis consisting
of 1-forms $\omega_{i}(\theta)\mathrm{d}\theta^{i}$ that only depend
on the variables $\theta$.

Compared to Algorithm 15 of \cite{KolarSchrotshamerSchoberl:2025},
which defines the corresponding sequence of codistributions related
to forward-flatness, it can be observed that the roles of the state
variables $x$ and the functions $f(x,u)$ are interchanged, and that
the backward-shift of Step 3 in \cite{KolarSchrotshamerSchoberl:2025}
is replaced by a forward-shift. This is reasonable, as the functions
$f(x,u)$ represent because of (\ref{eq:theta_zeta_coordinates})
just the state variables of the backward state representation (\ref{eq:sys_backward-}),
where compared to the forward state representation (\ref{eq:sys})
the time direction is reversed.
\begin{rem}

In \cite{SchrotshamerKolarSchoberl:2026-2} it has been shown that
the backward-flatness problem for a system (\ref{eq:sys}) can be
translated into a forward-flatness problem for a system $\theta^{+}=\psi_{x}(\theta,\zeta)$,
which is denoted there as associated system and which can be obtained
from the backward state representation (\ref{eq:sys_backward-}) by
replacing $\theta^{-}$ with $\theta^{+}$. Thus, the forward-flatness
sequence according to Algorithm 15 of \cite{KolarSchrotshamerSchoberl:2025}
becomes applicable. In the present contribution, instead of modifying
the system we modify the sequence, such that it becomes directly applicable
to the original system (\ref{eq:sys}), and determining the system
$\theta^{+}=\psi_{x}(\theta,\zeta)$ is not needed. Also all arguments
and proofs in this paper are solely based on (transformed versions
of) the original system and independent of the link between forward-
and backward-flatness established in \cite{SchrotshamerKolarSchoberl:2026-2}.
\end{rem}

From a computational point of view, computing the backward-flatness
sequence according to Algorithm~\ref{alg:definition_sequence} is
even easier than computing the forward-flatness sequence of \cite{KolarSchrotshamerSchoberl:2025}.
Since the distribution $\mathrm{span}\{\partial_{u}\}=\mathrm{span}\{\mathrm{d}x\}^{\perp}$
in Step 2 corresponds to the input variables and is thus straightened
out, the computation of the Lie derivatives for the invariant extension
is particularly simple. A basis of the corresponding distribution
$\mathrm{span}\{\mathrm{d}f\}^{\perp}$ of \cite{KolarSchrotshamerSchoberl:2025},
in contrast, consists of more general vector fields of the form $v_{x}^{i}(x,u)\partial_{x^{i}}+v_{u}^{j}(x,u)\partial_{u^{j}}$.
However, also in the latter case, computing Lie derivatives is a straightforward
task anyway.

The codistributions defined by Algorithm \ref{alg:definition_sequence}
have the following properties, the proof of which can be performed
analogously to the corresponding proofs for the forward-flatness sequence
in \cite{KolarSchrotshamerSchoberl:2025}.\footnote{With the roles of $x$ and $f$ as well as forward- and backward-shifts
interchanged as described above, and using coordinates $(x,u)$ instead
of $(\theta,\zeta)$ in the integrability proof.}
\begin{prop}
The codistributions $P_{1},\ldots,P_{\bar{k}}$ are integrable and
form a nested sequence
\begin{equation}
P_{\bar{k}}\subset P_{\bar{k}-1}\subset\ldots\subset P_{1}\,.\label{eq:sequence}
\end{equation}
\end{prop}

The fact that the codistributions (\ref{eq:sequence}) are nested
is also important to guarantee that the algorithm terminates after
a finite number of steps, and the integrability will be essential
regarding their connection with system decompositions (\ref{eq:basic_decomposition_backward-flat}).

\subsection{\protect\label{subsec:RepeatedSystemDecompositionsBackwardFlatness}Repeated
System Decompositions and Backward-flatness}

In this subsection, we establish a connection between the sequence
of codistributions (\ref{eq:sequence}), repeated system decompositions
(\ref{eq:basic_decomposition_backward-flat}), and backward-flatness,
such that finally necessary and sufficient conditions are obtained.
The main arguments are similar as in \cite{KolarSchrotshamerSchoberl:2025},
but make extensive use of the backward state representation (\ref{eq:sys_backward-})
of a system (\ref{eq:sys}). Furthermore, while for forward-flat systems
the existence of a triangular decomposition has already been shown
in \cite{KolarSchoberlDiwold:2019}, we have to prove that backward-flat
systems also allow a corresponding triangular decomposition (\ref{eq:basic_decomposition_backward-flat}).
First, we prove the following result.
\begin{thm}
\label{thm:relation_flatness_P2}For a backward-flat discrete-time
system (\ref{eq:sys}) resp. (\ref{eq:sys_backward-}), the sequence
(\ref{eq:sequence}) meets $\dim(P_{2})<\dim(P_{1})$.
\end{thm}

\begin{proof}
With $\dim(P_{1})=n$, it is sufficient to show that the dimension
of the codistribution $P_{2}^{-}$ of Step 2 of Algorithm \ref{alg:definition_sequence}
meets $\dim(P_{2}^{-})<n$, since the forward-shift of Step~3 does
not change the dimension. In coordinates (\ref{eq:theta_zeta_coordinates}),
with $P_{1}=\mathrm{span}\{\mathrm{d}f\}$ the intersection $P_{1}\cap\mathrm{span}\{\mathrm{d}x\}$
of Step~1 is given by $\mathrm{span}\{\mathrm{d}\theta\}\cap\mathrm{span}\{\mathrm{d}\psi_{x}\}$.
A 1-form $\omega=\omega_{i}(\theta,\zeta)\mathrm{d}\psi_{x}^{i}$
consisting of linear combinations of the differentials $\mathrm{d}\psi_{x}^{i}$
is contained in this intersection if and only if its coefficients
$\omega_{i}(\theta,\zeta)$ meet
\[
\omega_{i}(\theta,\zeta)\partial_{\zeta^{j}}\psi_{x}^{i}=0\,,\quad j=1,\ldots,m\,,
\]
which means that all differentials $\mathrm{d}\zeta$ cancel out and
hence $\omega\in\mathrm{span}\{\mathrm{d}\theta\}$. Using the contraction
of a vector field and a 1-form, in coordinates $(x,u)$ this condition
can be written as
\[
(\partial_{\zeta^{j}}\psi_{x}^{i}(\theta,\zeta)\circ\hat{\psi}(x,u))\partial_{x^{i}}\rfloor(\omega_{i}(\theta,\zeta)\circ\hat{\psi}(x,u))\mathrm{d}x^{i}=0\,,
\]
$j=1,\ldots,m$, with $(\theta,\zeta)=\hat{\psi}(x,u)$ denoting the
transformation (\ref{eq:theta_zeta_coordinates}). Consequently, the
annihilator of $P_{1}\cap\mathrm{span}\{\mathrm{d}x\}$ is given by
the distribution
\begin{equation}
\mathrm{span}\{(\partial_{\zeta^{j}}\psi_{x}^{i}(\theta,\zeta)\circ\hat{\psi}(x,u))\partial_{x^{i}},\,\partial_{u^{j}},\,j=1,\ldots,m\}\,.\label{eq:annihilator_of_intersection}
\end{equation}
In the remainder of the proof, we will show that (\ref{eq:annihilator_of_intersection})
contains an at least $(m+1)$-dimensional subdistribution which is
invariant w.r.t. $\mathrm{span}\{\partial_{u}\}$. Since the annihilator
of such an $(m+1)$-dimensional invariant subdistribution is an $(n-1)$-dimensional
codistribution which is invariant w.r.t. $\mathrm{span}\{\partial_{u}\}$
and contains $P_{1}\cap\mathrm{span}\{\mathrm{d}x\}$, the smallest
invariant extension $P_{2}^{-}$ of $P_{1}\cap\mathrm{span}\{\mathrm{d}x\}$
is then at most $(n-1)$-dimensional.

The $m$ basis vector fields $\partial_{u^{j}}$ are clearly invariant,
and thus we only have to show that for a backward-flat system there
always exists at least one linear combination of the vector fields
$(\partial_{\zeta^{j}}\psi_{x}^{i}(\theta,\zeta)\circ\hat{\psi}(x,u))\partial_{x^{i}}$,
$j=1,\ldots,m$ which is independent of $u$. The construction of
this linear combination is similar as in the forward-flat case discussed
in \cite{KolarSchoberlDiwold:2019} and based on the identity
\begin{equation}
\delta_{y}^{-1}(F_{\theta}^{i})=\psi_{x}^{i}(F_{\theta},F_{\zeta})\,,\quad i=1,\ldots,n\,,\label{eq:identity_psi_x}
\end{equation}
which follows from substituting the parameterizations $F_{x}$, $F_{\theta}$
and $F_{\zeta}$ into (\ref{eq:psi_x}) and subsequently using the
relation $F_{x}^{i}=\delta_{y}^{-1}(F_{\theta}^{i})$ with the inverse
$\delta_{y}^{-1}$ of (\ref{eq:forward_shift_operator_y}). Select
an $s\in\{1,\ldots,m\}$ such that $F_{x}$ depends on some shift
of $y^{s}$, and let $r$ be the largest integer such that $\partial_{y_{[-r]}^{s}}F_{x}^{i}\neq0$
for at least one $i\in\{1,\ldots,n\}$. Differentiating both sides
of (\ref{eq:identity_psi_x}) with respect to $y_{[-r]}^{s}$ yields
\[
\partial_{y_{[-r]}^{s}}\left(\delta_{y}^{-1}(F_{\theta}^{i})\right)=\left(\partial_{\zeta^{j}}\psi_{x}^{i}\circ F\right)\partial_{y_{[-r]}^{s}}F_{\zeta}^{j}\,,
\]
$i=1,\ldots,n$, which follows from an application of the chain rule
and the fact that $F_{\theta}$ is independent of $y_{[-r]}^{s}$
due to the choice of $r$ and $F_{\theta}=\delta_{y}(F_{x})$. Since
the shift operator $\delta_{y}$ of the trivial system only substitutes
variables, backward-shifting and subsequently differentiating with
respect to $y_{[-r]}^{s}$ is equivalent to first differentiating
with respect to $y_{[-r+1]}^{s}$ and performing the backward-shift
afterwards. Thus,
\begin{equation}
\delta_{y}^{-1}\left(\partial_{y_{[-r+1]}^{s}}F_{\theta}^{i}\right)=\left(\partial_{\zeta^{j}}\psi_{x}^{i}\circ F\right)\partial_{y_{[-r]}^{s}}F_{\zeta}^{j}\,,\label{eq:identity_psi_x_diff_shift}
\end{equation}
$i=1,\ldots,n$. Substituting now the backward-flat output (\ref{eq:backward-flat_output_theta_zeta})
and its shifts into (\ref{eq:identity_psi_x_diff_shift}) results
in an identity of the form
\begin{equation}
\delta^{-1}(\tilde{w}^{i}(\ldots,\zeta_{[-1]},\zeta,\theta))=(\partial_{\zeta^{j}}\psi_{x}^{i})\tilde{v}^{j}(\ldots,\zeta_{[-1]},\zeta,\theta)\label{eq:identity_wtilde_vtilde_shift}
\end{equation}
with functions $\tilde{w}^{i}(\ldots,\zeta_{[-1]},\zeta,\theta)$
and $\tilde{v}^{j}(\ldots,\zeta_{[-1]},\zeta,\theta)$, where it should
be noted that $\partial_{\zeta^{j}}\psi_{x}^{i}\circ F$ reduces to
$\partial_{\zeta^{j}}\psi_{x}^{i}$ and that $\delta_{y}^{-1}$ is
replaced by the backward-shift operator (\ref{eq:backward_shift_operator}).
Evaluating the expression on the left-hand side of (\ref{eq:identity_wtilde_vtilde_shift})
according to (\ref{eq:backward_shift_operator}) yields the identity
\begin{equation}
\tilde{w}^{i}(\ldots,\zeta_{[-2]},\zeta_{[-1]},\psi_{x}(\theta,\zeta))=(\partial_{\zeta^{j}}\psi_{x}^{i})\tilde{v}^{j}(\ldots,\zeta_{[-1]},\zeta,\theta)\,,\label{eq:identity_wtilde_vtilde}
\end{equation}
which holds locally for all values of $\ldots,\zeta_{[-1]},\zeta,\theta$.
Thus, it also holds on subspaces defined by $\zeta_{[-1]}=c_{1}$,
$\zeta_{[-2]}=c_{2}$, $\ldots$, with suitable constant values $c_{1},c_{2},\ldots$
such that localness is not violated. On such a subspace, (\ref{eq:identity_wtilde_vtilde})
reads as
\[
\tilde{w}^{i}(\ldots,c_{2},c_{1},\psi_{x}(\theta,\zeta))=(\partial_{\zeta^{j}}\psi_{x}^{i})\tilde{v}^{j}(\ldots,c_{1},\zeta,\theta)\,,
\]
and with $w^{i}(\psi_{x}(\theta,\zeta))=\tilde{w}^{i}(\ldots,c_{2},c_{1},\psi_{x}(\theta,\zeta))$
and $v^{j}(\zeta,\theta)=\tilde{v}^{j}(\ldots,c_{1},\zeta,\theta)$
we get
\begin{equation}
w^{i}(\psi_{x}(\theta,\zeta))=(\partial_{\zeta^{j}}\psi_{x}^{i})v^{j}(\zeta,\theta)\,.\label{eq:identity_w_v}
\end{equation}
Finally, a coordinate change from $(\theta,\zeta)$ to $(x,u)$ by
substituting (\ref{eq:theta_zeta_coordinates}) into (\ref{eq:identity_w_v})
yields the relations
\[
w^{i}(x)=((\partial_{\zeta^{j}}\psi_{x}^{i})\circ\hat{\psi}(x,u))(v^{j}(\zeta,\theta)\circ\hat{\psi}(x,u))\,,
\]
$i=1,\ldots,n$. Thus, there exist functions $v^{j}(\zeta,\theta)\circ\hat{\psi}(x,u)$,
$j=1,\ldots,m$ such that a corresponding linear combination of the
vector fields $(\partial_{\zeta^{j}}\psi_{x}^{i}(\theta,\zeta)\circ\hat{\psi}(x,u))\partial_{x^{i}}$,
$j=1,\ldots,m$ has the form $w^{i}(x)\partial_{x^{i}}$, which is
independent of $u$. Because of $\partial_{y_{[-r]}^{s}}F_{x}^{i}\neq0$
for at least one $i\in\{1,\ldots,n\}$, there always exists a choice
for the subspace defined by $\zeta_{[-1]}=c_{1}$, $\zeta_{[-2]}=c_{2}$,
$\ldots$ such that this vector field $w^{i}(x)\partial_{x^{i}}$
does not vanish identically. Hence, (\ref{eq:annihilator_of_intersection})
indeed contains an at least $(m+1)$-dimensional subdistribution which
is invariant w.r.t. $\mathrm{span}\{\partial_{u}\}$, and the proof
is complete.
\end{proof}
The relation between the sequence (\ref{eq:sequence}) and the existence
of a triangular decomposition (\ref{eq:basic_decomposition_backward-flat})
is as follows.
\begin{thm}
\label{thm:relation_sequence_decomposition}A discrete-time system
(\ref{eq:sys}) resp. (\ref{eq:sys_backward-}) can be transformed
into a triangular form (\ref{eq:basic_decomposition_backward-flat})
with $\dim(\bar{\theta}_{1})\geq1$ and $\mathrm{rank}(\partial_{\bar{\zeta}_{1}}\psi_{\bar{x}_{1}})=\dim(\bar{\theta}_{1})$
if and only if the sequence (\ref{eq:sequence}) meets $\dim(P_{2})<\dim(P_{1})$.
\end{thm}

The proof is given in the appendix. Combining Theorem \ref{thm:relation_flatness_P2}
and Theorem \ref{thm:relation_sequence_decomposition} immediately
yields the following corollary.
\begin{cor}
\label{cor:basic_decomposition_backward-flat}A backward-flat discrete-time
system (\ref{eq:sys}) resp. (\ref{eq:sys_backward-}) can be transformed
into a triangular form (\ref{eq:basic_decomposition_backward-flat})
with $\dim(\bar{\theta}_{1})\geq1$ and $\mathrm{rank}(\partial_{\bar{\zeta}_{1}}\psi_{\bar{x}_{1}})=\dim(\bar{\theta}_{1})$.
\end{cor}

So far, we have only established a connection between the codistribution
$P_{2}$ and the existence of a first decomposition step (\ref{eq:basic_decomposition_backward-flat})
for a backward-flat system. To establish a connection between the
other codistributions of the sequence (\ref{eq:sequence}) and the
existence of repeated decompositions (\ref{eq:basic_decomposition_backward-flat}),
the following technical result, which is proven in the appendix, is
needed.
\begin{lem}
\label{lem:sequence_subsystem}Consider a system (\ref{eq:sys}) resp.
(\ref{eq:sys_backward-}) with the corresponding sequence (\ref{eq:sequence})
as well as a decomposition (\ref{eq:basic_decomposition_backward-flat})
such that $P_{2}=\mathrm{span}\{\mathrm{d}\bar{\theta}_{2}\}$. If
$P_{k}^{\prime}$, $k\geq1$ denotes the sequence (\ref{eq:sequence})
computed for the subsystem (\ref{eq:decomposition_subsystem}) on
a smaller-dimensional manifold with coordinates $(\bar{\theta}_{1},\bar{\theta}_{2},\bar{\zeta}_{2})$,
then $P_{k}^{\prime}=P_{k+1}$, $k\geq1$.
\end{lem}

Now we can prove our main result.
\begin{thm}
\label{thm:test_backward_flatness}A system (\ref{eq:sys}) resp.
(\ref{eq:sys_backward-}) is backward-flat if and only if the sequence
(\ref{eq:sequence}) terminates with $P_{\bar{k}}=0$.
\end{thm}

\begin{proof}
Combining Corollary \ref{cor:basic_decomposition_backward-flat} and
Lemma \ref{lem:flatness_properties_basic_decomposition} shows that
a system (\ref{eq:sys}) resp. (\ref{eq:sys_backward-}) is backward-flat
if and only if it can be decomposed repeatedly until in some step
the subsystem (\ref{eq:decomposition_subsystem}) is trivial with
$\dim(\bar{\theta}_{2})=0$. Theorem \ref{thm:relation_sequence_decomposition}
and Lemma \ref{lem:sequence_subsystem} assure that the existence
of these repeated decompositions can be checked by computing the codistributions
of the sequence (\ref{eq:sequence}). Since the dimensions of the
codistributions $P_{k},\,k\geq2$ correspond to the dimensions of
the state space of the successively computed subsystems (\ref{eq:decomposition_subsystem})
with minimal $\dim(\bar{\theta}_{2})$ in each step, the last subsystem
is trivial if and only if $P_{\bar{k}}=0$.
\end{proof}
Since static feedback linearizable systems are both forward- and backward-flat,
in this special case both the forward-flatness sequence of \cite{KolarSchrotshamerSchoberl:2025}
as well as the backward-flatness sequence (\ref{eq:sequence}) terminate
with $P_{\bar{k}}=0$. For static feedback linearizable systems, however,
Step 2 of Algorithm~\ref{alg:definition_sequence} is trivial, since
$P_{k}\cap\mathrm{span}\{\mathrm{d}x\}$ is already invariant w.r.t.
$\mathrm{span}\{\partial_{u}\}$ and hence $P_{k+1}^{-}=P_{k}\cap\mathrm{span}\{\mathrm{d}x\}$
for $k\geq1$.

\subsection{\protect\label{subsec:CalculationOfBackwardFlatOutputs}Calculation
of Backward-flat Outputs}

It is important to emphasize that applying Theorem~\ref{thm:test_backward_flatness}
to a system (\ref{eq:sys}) does not necessitate in any way the computation
of the corresponding system representation (\ref{eq:sys_backward-}),
even though the latter has been used extensively in the proofs. This
is advantageous from a computational point of view, since computing
(\ref{eq:sys_backward-}) requires an inversion of the map (\ref{eq:theta_zeta_coordinates}).
The system representation (\ref{eq:sys_backward-}) is only needed
in case of a positive result for determining a backward-flat output,
which can be obtained systematically by performing the repeated decompositions
(\ref{eq:basic_decomposition_backward-flat}) induced by the sequence
(\ref{eq:sequence}) and a repeated application of Lemma \ref{lem:flatness_properties_basic_decomposition}.
As shown for the first decomposition step in the sufficiency part
of the proof of Theorem \ref{thm:relation_sequence_decomposition},
these decompositions can be derived by successively straightening
out the integrable codistributions $P_{k}$, $k\geq2$ by transformations
(\ref{eq:decomposition_state_transformation}) and transforming the
resulting systems (\ref{eq:P2_straightened_out_sys}) by further transformations
(\ref{eq:decompostion_input_transformation}) into the form (\ref{eq:basic_decomposition_backward-flat}).
A flat output of the last, trivial subsystem (\ref{eq:decomposition_subsystem})
with $\dim(\bar{\theta}_{2})=0$ corresponding to $P_{\bar{k}}=0$
is given by its remaining variables $(\bar{\theta}_{1},\bar{\zeta}_{2})$,
which are obviously not restricted by any difference equation. Adding
the (possibly empty) redundant variables $\tilde{\zeta}_{1}$ according
to item \ref{enu:case_redundant_inputs_basic_decomposition} of Lemma
\ref{lem:flatness_properties_basic_decomposition} yields a backward-flat
output for the complete system (\ref{eq:basic_decomposition_backward-flat})
of this last decomposition step, and by adding also the redundant
variables $\tilde{\zeta}_{1}$ of all previous decomposition steps,
a backward-flat output of the original system (\ref{eq:sys_backward-})
follows. To get this flat output in the original coordinates $(\theta,\zeta)$
of the system representation (\ref{eq:sys_backward-}), it is of course
necessary to apply the corresponding inverse coordinate transformations.
Since all calculations are performed on a manifold with coordinates
$(\theta,\zeta)$, the obtained backward-flat output can only depend
on these variables, and backward-shifts $\zeta_{[-Q_{1},-1]}$ as
in the general form (\ref{eq:backward-flat_output_theta_zeta}) do
not appear. Thus, substituting (\ref{eq:theta_zeta_coordinates})
to express the flat output in the coordinates of the classical state
representation (\ref{eq:sys}) yields a backward-flat output of the
form $y=\varphi(x,u)$. Furthermore, based on the repeated system
decompositions (\ref{eq:basic_decomposition_backward-flat}), also
the parameterization (\ref{eq:backward-flat_param}) of the system
variables by the backward-flat output can be obtained systematically.
If the parameterization of the variables $\bar{\theta}_{1},\bar{\theta}_{2},\bar{\zeta}_{2}$
of a subsystem (\ref{eq:decomposition_subsystem}) is known (which
is always the case for the trivial system after the last decomposition
step) and $\dim(\bar{\zeta}_{1})-\dim(\bar{\theta}_{1})$ suitable
components $\tilde{\zeta}_{1}$ of $\bar{\zeta}_{1}$ have been selected
as additional components of the flat output, the parameterization
of the $\dim(\bar{\theta}_{1})$ remaining components $\hat{\zeta}_{1}$
of $\bar{\zeta}_{1}$ follows from the equations (\ref{eq:decomposition_feedback})
with $\mathrm{rank}(\partial_{\bar{\zeta}_{1}}\psi_{\bar{x}_{1}})=\dim(\bar{\theta}_{1})$
by an application of the implicit function theorem. Repeating this
procedure for all decomposition steps and applying the corresponding
inverse coordinate transformations yields a parameterization (\ref{eq:backward-flat_param_theta_zeta})
for the backward state representation (\ref{eq:sys_backward-}), and
with (\ref{eq:coord_transformation_psi}) the parameterization (\ref{eq:backward-flat_param})
follows. As a consequence of this stepwise calculation, also a bound
for the maximal order of the backward-shifts in (\ref{eq:backward-flat_param})
can be derived.
\begin{thm}
\label{thm:properties_backward-flat_output}For a backward-flat system
(\ref{eq:sys}) there exists a backward-flat output (\ref{eq:backward-flat_output})
with the following properties.
\end{thm}

\begin{enumerate}
\item \label{enu:xu}The backward-flat output has the form $y=\varphi(x,u)$,
i.e., does not depend on backward-shifts of the variables $\zeta$
(cf. \cite{SchrotshamerKolarSchoberl:2026-2}).
\item \label{enu:bound}The maximal order $\max\{r_{1,1},\ldots,r_{1,m}\}$
of the backward-shifts in the corresponding parameterization (\ref{eq:backward-flat_param})
of the system variables does not exceed $\bar{k}-1$, with $P_{\bar{k}}$
denoting the last codistribution of the sequence (\ref{eq:sequence}).
\end{enumerate}
\begin{proof}
The fact that a backward-flat output which is determined based on
the repeated system decompositions induced by the sequence (\ref{eq:sequence})
is of the form $y=\varphi(x,u)$ has already been explained above.
Furthermore, since the equations (\ref{eq:decomposition_feedback})
involve only a one-fold backward-shift (of the variables $\bar{\theta}_{1}$),
the order of the backward-shifts of the flat output that occur in
the parameterization (\ref{eq:backward-flat_param}) can only increase
by one with every decomposition step. Since the number of decomposition
steps is given by $\bar{k}-1$, also the property \ref{enu:bound}
follows.
\end{proof}
A backward-flat output with these properties can actually even be
computed in the original coordinates $(x,u)$, without explicitly
performing decompositions of the backward state representation (\ref{eq:sys_backward-})
and without straightening out the whole sequence (\ref{eq:sequence}).
Based on the repeated triangular decompositions (\ref{eq:basic_decomposition_backward-flat})
induced by the sequence (\ref{eq:sequence}), with the last subsystem
(\ref{eq:decomposition_subsystem}) being trivial and the equations
(\ref{eq:decomposition_feedback}) satisfying the rank condition $\mathrm{rank}(\partial_{\bar{\zeta}_{1}}\psi_{\bar{x}_{1}})=\dim(\bar{\theta}_{1})$
in every decomposition step, determining a backward-flat output actually
amounts to selecting a minimal number of components of the transformed
state variables $\bar{\theta}$ such that all other state variables
can be expressed by the selected ones and their backward-shifts. With
the system equations $\psi_{\bar{x}}(\bar{\theta},\bar{\zeta})=\bar{\theta}^{-}$
and the implicit function theorem, it is then guaranteed that also
all input variables $\bar{\zeta}$ can be parameterized by applying
one more backward-shift and, in case of $\mathrm{rank}(\partial_{\bar{\zeta}}\psi_{\bar{x}})<m$,
adding $m-\mathrm{rank}(\partial_{\bar{\zeta}}\psi_{\bar{x}})$ suitable
components of $\bar{\zeta}$ to the components of the backward-flat
output that have been determined so far. Since the codistributions
(\ref{eq:sequence}) are spanned by the differentials of the transformed
state variables $\bar{\theta}$, this procedure can be described in
a coordinate-independent fashion as follows. Because of the repeated
application of the backward-shift operator (\ref{eq:backward_shift_operator}),
the calculations have to be performed on a manifold with coordinates
$(\ldots,\zeta_{[-1]},x,u)$, including a sufficient number of backward-shifts
of the variables $\zeta$.

\begin{algo}\label{alg:flat_output_codistribution}

Let $S_{\bar{k}}=0$ and $P_{0}=\mathrm{span}\{\mathrm{d}x,\mathrm{d}u\}$,
and repeat the following steps for $k=\bar{k},\ldots,1$:\textbf{\vspace{-0.2cm}
}
\begin{enumerate}
\item[\emph{1.}] Select an integrable subcodistribution $Y_{k-1}\subset P_{k-1}$
of minimal dimension such that\footnote{The sum of two codistributions is spanned by the union of their bases,
see e.g. \cite{NijmeijervanderSchaft:1990}. In the case $P_{k-1}\subset S_{k}+\delta^{-1}(S_{k})$,
the step is trivial with $Y_{k-1}=0$.}
\[
P_{k-1}\subset S_{k}+\delta^{-1}(S_{k})+Y_{k-1}\,.
\]
\item[\emph{2.}] Define $S_{k-1}=S_{k}+\delta^{-1}(S_{k})+Y_{k-1}$.\textbf{\vspace{-0.2cm}
}
\end{enumerate}
\end{algo}

The determined codistributions $Y_{\bar{k}-1},\ldots,Y_{0}$ give
rise to a backward-flat output.
\begin{thm}
\label{thm:flat_output_codistribution}Let $\varphi_{\bar{k}-1},\ldots,\varphi_{0}$
denote functions such that the integrable codistributions $Y_{\bar{k}-1},\ldots,Y_{0}$
determined by Algorithm~\ref{alg:flat_output_codistribution} are
given by
\[
Y_{\bar{k}-1}=\mathrm{span}\{\mathrm{d}\varphi_{\bar{k}-1}\},\ldots,Y_{0}=\mathrm{span}\{\mathrm{d}\varphi_{0}\}\,,
\]
with $\varphi_{k-1}$ defined as empty for those $k$ where $Y_{k-1}=0$.
Then $y=(\varphi_{\bar{k}-1},\ldots,\varphi_{0})$ is a backward-flat
output (\ref{eq:backward-flat_output}) of the system (\ref{eq:sys}),
with the properties stated in Theorem~\ref{thm:properties_backward-flat_output}.
\end{thm}

\begin{proof}
Since the Frobenius theorem allows to straighten out a sequence of
nested codistributions simultaneously, there exists a coordinate transformation
$(\bar{\theta},\bar{\zeta})=\Phi(x,u)$ such that
\[
\begin{aligned}P_{0} & =\mathrm{span}\{\mathrm{d}\bar{\theta}_{\bar{k}-1},\mathrm{d}\bar{\theta}_{\bar{k}-2},\ldots,\mathrm{d}\bar{\theta}_{1},\mathrm{d}\bar{\zeta}\}\\
P_{1} & =\mathrm{span}\{\mathrm{d}\bar{\theta}_{\bar{k}-1},\mathrm{d}\bar{\theta}_{\bar{k}-2},\ldots,\mathrm{d}\bar{\theta}_{1}\}\\
 & \:\:\vdots\\
P_{\bar{k}-2} & =\mathrm{span}\{\mathrm{d}\bar{\theta}_{\bar{k}-1},\mathrm{d}\bar{\theta}_{\bar{k}-2}\}\\
P_{\bar{k}-1} & =\mathrm{span}\{\mathrm{d}\bar{\theta}_{\bar{k}-1}\}\\
P_{\bar{k}} & =0\,,
\end{aligned}
\]
with $\bar{\theta}_{k}$, $k=1,\ldots,\bar{k}-1$ corresponding to
the state variables of the equations (\ref{eq:decomposition_feedback})
in the $k$-th decomposition step. Starting with $k=\bar{k}$, $S_{\bar{k}}=0$
and hence $Y_{\bar{k}-1}=P_{\bar{k}-1}=\mathrm{span}\{\mathrm{d}\bar{\theta}_{\bar{k}-1}\}$.
Thus, in the last decomposition step where the subsystem (\ref{eq:decomposition_subsystem})
is trivial, with $y_{\bar{k}-1}=\bar{\theta}_{\bar{k}-1}$ all state
variables become components of the backward-flat output. The rank
condition for the equations (\ref{eq:decomposition_feedback}) guarantees
that the trajectories of $y_{\bar{k}-1}$ are not restricted by any
difference equation, which is a necessary condition for all components
of a flat output. Next, if for $k=\bar{k}-1$ the additional state
variables $\bar{\theta}_{\bar{k}-2}$ can already be expressed by
$y_{\bar{k}-1}$ and its backward-shift alone (by using the rank condition
for the equations (\ref{eq:decomposition_feedback}) of the previous
step and applying the implicit function theorem), $Y_{\bar{k}-2}=0$
and $y_{\bar{k}-2}$ remains empty. Otherwise, a minimal number of
components $y_{\bar{k}-2}$ of $\bar{\theta}_{\bar{k}-2}$ (or, more
generally, functions of $\bar{\theta}_{\bar{k}-2}$ and $\bar{\theta}_{\bar{k}-1}$)
can be selected such that $\bar{\theta}_{\bar{k}-2}$ can be expressed
as a function of $y_{\bar{k}-1}$, its backward-shift, and $y_{\bar{k}-2}$.
Continuing this procedure until $k=2$ yields a parameterization of
all state variables $\bar{\theta}_{\bar{k}-1},\bar{\theta}_{\bar{k}-2},\ldots,\bar{\theta}_{1}$
by $y_{\bar{k}-1},y_{\bar{k}-2},\ldots,y_{1}$ and their backward-shifts.
If the system meets $\mathrm{rank}(\partial_{\bar{\zeta}}\psi_{\bar{x}})=m$,
then for $k=1$ with $P_{0}=\mathrm{span}\{\mathrm{d}\bar{\theta}_{\bar{k}-1},\mathrm{d}\bar{\theta}_{\bar{k}-2},\ldots,\mathrm{d}\bar{\theta}_{1},\mathrm{d}\bar{\zeta}\}$
an application of the implicit function theorem to the system equations
$\psi_{\bar{x}}(\bar{\theta},\bar{\zeta})=\bar{\theta}^{-}$ shows
that also all input variables $\bar{\zeta}$ can already be expressed
by $y_{\bar{k}-1},y_{\bar{k}-2},\ldots,y_{1}$ and their backward-shifts.
Hence, in this case, $Y_{0}=0$ and $y_{0}$ remains empty. Otherwise,
a minimal number of components $y_{0}$ of $\bar{\zeta}$ (or, more
generally, functions of $\bar{\zeta}$ and $\bar{\theta}$) can be
selected such that finally all components of $\bar{\zeta}$ can be
expressed as functions of the backward-flat output $y=(y_{\bar{k}-1},\ldots,y_{0})$
and its backward-shifts. Since this procedure is actually only a reformulation
of the argumentation prior to Theorem \ref{thm:properties_backward-flat_output},
the obtained backward-flat output has the same properties \ref{enu:xu}
and \ref{enu:bound}.
\end{proof}
The computational advantage of determining a backward-flat output
via Algorithm~\ref{alg:flat_output_codistribution} and Theorem~\ref{thm:flat_output_codistribution}
is that it requires an application of the Frobenius theorem only for
those codistributions of the sequence (\ref{eq:sequence}) where Step~1
of Algorithm~\ref{alg:flat_output_codistribution} is nontrivial,
i.e., $P_{k-1}\not\subset S_{k}+\delta^{-1}(S_{k})$. Furthermore,
even though the proof of Theorem~\ref{thm:flat_output_codistribution}
relies on the existence of the repeated triangular decompositions
of the backward state representation (\ref{eq:sys_backward-}), the
calculations themselves can be performed in the original coordinates
$(x,u)$.

\section{\protect\label{sec:Examples}Examples}

In this section, we illustrate our results by an academic example
and a discretized model of a quadrotor.

\subsection{Academic Example}

Consider the system
\begin{equation}
\begin{aligned}x^{1,+} & =x^{1}+x^{4}\,, & x^{3,+} & =x^{2}+x^{3}+x^{4}u^{2}\\
x^{2,+} & =x^{2}+u^{2}\,, & x^{4,+} & =u^{1}
\end{aligned}
\label{eq:academic_ex_sys}
\end{equation}
with the equilibrium $x_{0}=(x_{0}^{1},0,x_{0}^{3},0)$, $x_{0}^{1},x_{0}^{3}\in\mathbb{R}$
and $u_{0}=(0,0)$, which is not static feedback linearizable and
also not forward-flat. In the following, we compute the sequence (\ref{eq:sequence})
to show that it is backward-flat. For $k=1$ we have
\begin{multline*}
P_{1}=\mathrm{span}\{\mathrm{d}f\}=\mathrm{span}\{\mathrm{d}x^{1}+\mathrm{d}x^{4},\mathrm{d}x^{2}+\mathrm{d}u^{2},\\
\mathrm{d}x^{2}+\mathrm{d}x^{3}+u^{2}\mathrm{d}x^{4}+x^{4}\mathrm{d}u^{2},\mathrm{d}u^{1}\}\,,
\end{multline*}
and the intersection according to Step 1 of Algorithm \ref{alg:definition_sequence}
yields
\begin{multline*}
P_{1}\cap\mathrm{span}\{\mathrm{d}x\}=\mathrm{span}\{\mathrm{d}x^{1}+\mathrm{d}x^{4},\\
(x^{4}-1)\mathrm{d}x^{2}-\mathrm{d}x^{3}-u^{2}\mathrm{d}x^{4}\}\,.
\end{multline*}
This codistribution is not invariant w.r.t. $\mathrm{span}\{\partial_{u}\}$,
since the Lie derivative of the second 1-form of the above basis w.r.t.
the vector field $\partial_{u^{2}}$ is given by $-\mathrm{d}x^{4}$,
which is not contained in the codistribution. Adding this Lie derivative
in Step 2 results already in an invariant codistribution $P_{2}^{-}$,
and a basis which is independent of the coordinates $u$ is given
by
\[
P_{2}^{-}=\mathrm{span}\{\mathrm{d}x^{1},(x^{4}-1)\mathrm{d}x^{2}-\mathrm{d}x^{3},\mathrm{d}x^{4}\}\,.
\]
Applying the forward-shift of Step 3 yields the second codistribution
of the sequence (\ref{eq:sequence}) as
\begin{multline*}
P_{2}=\mathrm{span}\{\mathrm{d}x^{1}+\mathrm{d}x^{4},(u^{1}-2)\mathrm{d}x^{2}-\mathrm{d}x^{3}\\
-u^{2}\mathrm{d}x^{4}+(u^{1}-x^{4}-1)\mathrm{d}u^{2},\mathrm{d}u^{1}\}\,.
\end{multline*}
For $k=2$, the intersection of Step 1 yields
\[
P_{2}\cap\mathrm{span}\{\mathrm{d}x\}=\mathrm{span}\{\mathrm{d}x^{1}+\mathrm{d}x^{4}\}\,,
\]
which is obviously already invariant w.r.t. $\mathrm{span}\{\partial_{u}\}$.
Thus, Step 2 is trivial with $P_{3}^{-}=P_{2}\cap\mathrm{span}\{\mathrm{d}x\}$,
and the forward-shift of Step 3 yields the third codistribution of
the sequence as
\[
P_{3}=\mathrm{span}\{\mathrm{d}x^{1}+\mathrm{d}x^{4}+\mathrm{d}u^{1}\}\,.
\]
Finally, for $k=3$, the intersection of Step 1 results in $P_{3}\cap\mathrm{span}\{\mathrm{d}x\}=0$,
and consequently also $P_{4}^{-}=0$ and $P_{4}=0$. Thus, according
to Theorem \ref{thm:test_backward_flatness}, the system (\ref{eq:academic_ex_sys})
is backward-flat. A backward-flat output can be obtained by performing
the repeated system decompositions (\ref{eq:basic_decomposition_backward-flat})
that are induced by the sequence $P_{4}\subset P_{3}\subset P_{2}\subset P_{1}$,
as described subsequent to Theorem \ref{thm:test_backward_flatness}.
First, let us introduce coordinates (\ref{eq:theta_zeta_coordinates})
with $\zeta=(x^{1}+x^{2},x^{2})$ such that the transformation is
invertible. With the inverse (\ref{eq:coord_transformation_psi}),
the backward state representation (\ref{eq:sys_backward-}) follows
as
\[
\begin{aligned}\zeta^{1}-\zeta^{2} & =\theta^{1,-}\\
\zeta^{2} & =\theta^{2,-}\\
\theta^{3}-\zeta^{2}-(\theta^{1}-\zeta^{1}+\zeta^{2})(\theta^{2}-\zeta^{2}) & =\theta^{3,-}\\
\theta^{1}-\zeta^{1}+\zeta^{2} & =\theta^{4,-}\,,
\end{aligned}
\]
and the integrable codistributions $P_{4}\subset P_{3}\subset P_{2}\subset P_{1}$
take the form
\[
\begin{aligned}P_{1} & =\mathrm{span}\{\mathrm{d}\theta^{1},\mathrm{d}\theta^{2},\mathrm{d}\theta^{3},\mathrm{d}\theta^{4}\}\\
P_{2} & =\mathrm{span}\{\mathrm{d}\theta^{1},(\theta^{4}-1)\mathrm{d}\theta^{2}-\mathrm{d}\theta^{3},\mathrm{d}\theta^{4}\}\\
P_{3} & =\mathrm{span}\{\mathrm{d}\theta^{1}+\mathrm{d}\theta^{4}\}\\
P_{4} & =0\,.
\end{aligned}
\]
Based on the Frobenius theorem, these nested integrable codistributions
can be straightened out simultaneously by a state transformation
\begin{equation}
\begin{aligned}\bar{\theta}_{1}^{1} & =\theta^{2}\\
\bar{\theta}_{2}^{1} & =\theta^{3}+\theta^{2}(1-\theta^{4})\\
\bar{\theta}_{2}^{2} & =\theta^{4}\\
\bar{\theta}_{3}^{1} & =\theta^{1}+\theta^{4}
\end{aligned}
\label{eq:academic_ex_theta_trafo}
\end{equation}
such that
\[
\begin{aligned}P_{1} & =\mathrm{span}\{\mathrm{d}\bar{\theta}_{3}^{1},\mathrm{d}\bar{\theta}_{2}^{1},\mathrm{d}\bar{\theta}_{2}^{2},\mathrm{d}\bar{\theta}_{1}^{1}\}\\
P_{2} & =\mathrm{span}\{\mathrm{d}\bar{\theta}_{3}^{1},\mathrm{d}\bar{\theta}_{2}^{1},\mathrm{d}\bar{\theta}_{2}^{2}\}\\
P_{3} & =\mathrm{span}\{\mathrm{d}\bar{\theta}_{3}^{1}\}\\
P_{4} & =0\,,
\end{aligned}
\]
and the transformed system reads as
\begin{equation}
\begin{aligned}\zeta^{2} & =\bar{\theta}_{1}^{1,-}\\
\bar{\theta}_{2}^{1}-\bar{\theta}_{1}^{1}(1+\bar{\theta}_{3}^{1}-2\bar{\theta}_{2}^{2}-\zeta^{1}+\zeta^{2}) & =\bar{\theta}_{2}^{1,-}\\
\bar{\theta}_{3}^{1}-\bar{\theta}_{2}^{2}-\zeta^{1}+\zeta^{2} & =\bar{\theta}_{2}^{2,-}\\
\bar{\theta}_{3}^{1}-\bar{\theta}_{2}^{2} & =\bar{\theta}_{3}^{1,-}\,.
\end{aligned}
\label{eq:academic_ex_sys_before_zeta_trafo}
\end{equation}
However, to achieve a first decomposition of the form (\ref{eq:basic_decomposition_backward-flat})
based on $P_{2}=\mathrm{span}\{\mathrm{d}\bar{\theta}_{2}^{1},\mathrm{d}\bar{\theta}_{2}^{2},\mathrm{d}\bar{\theta}_{3}^{1}\}$,
a further transformation (\ref{eq:decompostion_input_transformation})
of the variables $\zeta$ is required.\footnote{Note that $\bar{\theta}_{2}$ in (\ref{eq:basic_decomposition_backward-flat})
corresponds to $(\bar{\theta}_{2}^{1},\bar{\theta}_{2}^{2},\bar{\theta}_{3}^{1})$
in ($\ref{eq:academic_ex_sys_before_zeta_trafo}$), where the coordinates
$\bar{\theta}$ are already adapted to the whole sequence of decompositions.} As described in the sufficiency part of the proof of Theorem \ref{thm:relation_sequence_decomposition},
this transformation can be derived by a simple normalization of the
left-hand side of the system equations. Since the rank of the Jacobian
matrix of the last three rows of the left-hand side of ($\ref{eq:academic_ex_sys_before_zeta_trafo}$)
w.r.t. $\zeta$ is one, only one equation can be normalized. After
a normalization of the third equation by the transformation
\[
\begin{aligned}\bar{\zeta}_{1}^{1} & =\zeta^{1}\\
\bar{\zeta}_{2}^{1} & =\bar{\theta}_{3}^{1}-\bar{\theta}_{2}^{2}-\zeta^{1}+\zeta^{2}\,,
\end{aligned}
\]
the system ($\ref{eq:academic_ex_sys_before_zeta_trafo}$) exhibits
the triangular form
\begin{equation}
\begin{aligned}\bar{\zeta}_{1}^{1}+\bar{\zeta}_{2}^{1}-\bar{\theta}_{3}^{1}+\bar{\theta}_{2}^{2} & =\bar{\theta}_{1}^{1,-}\\
\bar{\theta}_{2}^{1}-\bar{\theta}_{1}^{1}(1-\bar{\theta}_{2}^{2}+\bar{\zeta}_{2}^{1}) & =\bar{\theta}_{2}^{1,-}\\
\bar{\zeta}_{2}^{1} & =\bar{\theta}_{2}^{2,-}\\
\bar{\theta}_{3}^{1}-\bar{\theta}_{2}^{2} & =\bar{\theta}_{3}^{1,-}\,,
\end{aligned}
\label{eq:academic_ex_triangular_form}
\end{equation}
where the last three equations are independent of $\bar{\zeta}_{1}^{1}$.
Thus, the subsystem (\ref{eq:decomposition_subsystem}) of the first
decomposition step has state variables $(\bar{\theta}_{2}^{1},\bar{\theta}_{2}^{2},\bar{\theta}_{3}^{1})$
and inputs $(\bar{\theta}_{1}^{1},\bar{\zeta}_{2}^{1})$, while the
first equation of ($\ref{eq:academic_ex_triangular_form}$) with $\mathrm{dim}(\bar{\zeta}_{1}^{1})=\mathrm{dim}(\bar{\theta}_{1}^{1})=1$
is split off according to item (i) of Lemma \ref{lem:flatness_properties_basic_decomposition}.
In the second decomposition step based on this subsystem and $P_{3}=\mathrm{span}\{\mathrm{d}\bar{\theta}_{3}^{1}\}$,
no further transformation is required to achieve a triangular form
(\ref{eq:basic_decomposition_backward-flat}), since the last equation
of ($\ref{eq:academic_ex_triangular_form}$) is already independent
of $(\bar{\theta}_{1}^{1},\bar{\zeta}_{2}^{1})$. The subsystem (\ref{eq:decomposition_subsystem})
of the second decomposition step is thus given by the last equation
of ($\ref{eq:academic_ex_triangular_form}$), with state variable
$\bar{\theta}_{3}^{1}$ and inputs $(\bar{\theta}_{2}^{1},\bar{\theta}_{2}^{2})$,
whereas the second and third equation of ($\ref{eq:academic_ex_triangular_form}$)
with $\mathrm{dim}(\bar{\theta}_{1}^{1},\bar{\zeta}_{2}^{1})=\mathrm{dim}(\bar{\theta}_{2}^{1},\bar{\theta}_{2}^{2})=2$
are again split off according to item (i) of Lemma \ref{lem:flatness_properties_basic_decomposition}.
Hence, by a two-fold application of item (i) of Lemma \ref{lem:flatness_properties_basic_decomposition},
the system ($\ref{eq:academic_ex_triangular_form}$) is backward-flat
if and only if the subsystem
\begin{equation}
\bar{\theta}_{3}^{1}-\bar{\theta}_{2}^{2}=\bar{\theta}_{3}^{1,-}\label{eq:academic_ex_subsystem_P3}
\end{equation}
with the inputs $(\bar{\theta}_{2}^{1},\bar{\theta}_{2}^{2})$ is
backward-flat, and every backward-flat output of (\ref{eq:academic_ex_subsystem_P3})
is a backward-flat output of ($\ref{eq:academic_ex_triangular_form}$).
Finally, in the third decomposition step, because of $P_{4}=0$ the
subsystem (\ref{eq:decomposition_subsystem}) is trivial with empty
state and input $\bar{\theta}_{3}^{1}$, while the equation (\ref{eq:academic_ex_subsystem_P3})
with $\mathrm{dim}(\bar{\theta}_{2}^{1},\bar{\theta}_{2}^{2})>\mathrm{dim}(\bar{\theta}_{3}^{1})=1$
is split off according to item (ii) of Lemma \ref{lem:flatness_properties_basic_decomposition}.
A backward-flat output of the trivial system is given by its input
$\bar{\theta}_{3}^{1}$, which is obviously not restricted by any
difference equation. Adding the redundant input $\bar{\theta}_{2}^{1}$
of (\ref{eq:academic_ex_subsystem_P3}) yields a backward-flat output
$y=(\bar{\theta}_{3}^{1},\bar{\theta}_{2}^{1})$ of (\ref{eq:academic_ex_subsystem_P3}),
and consequently also of the complete system ($\ref{eq:academic_ex_triangular_form}$).
Substituting (\ref{eq:academic_ex_theta_trafo}) results in $y=(\theta^{1}+\theta^{4},\theta^{3}+\theta^{2}(1-\theta^{4}))$,
and in original coordinates $(x,u)$ the backward-flat output has
the form
\[
y=(x^{1}+x^{4}+u^{1},x^{3}+2x^{2}-x^{2}u^{1}+x^{4}u^{2}-u^{1}u^{2}+u^{2})\,.
\]
The corresponding parameterization (\ref{eq:backward-flat_param})
of the state- and input variables of (\ref{eq:academic_ex_sys}) is
given by
\[
\begin{aligned}x^{1} & =y_{[-2]}^{1}\\
x^{2} & =-\frac{y_{[-1]}^{2}-y_{[-2]}^{2}}{y_{[-1]}^{1}-2y_{[-2]}^{1}+y_{[-3]}^{1}-1}\\
x^{3} & =y_{[-2]}^{2}-\frac{\left(y_{[-2]}^{1}-y_{[-3]}^{1}\right)\left(y_{[-1]}^{2}-y_{[-2]}^{2}\right)}{y_{[-1]}^{1}-2y_{[-2]}^{1}+y_{[-3]}^{1}-1}\\
x^{4} & =y_{[-1]}^{1}-y_{[-2]}^{1}\\
u^{1} & =y^{1}-y_{[-1]}^{1}\\
u^{2} & =-\frac{y^{2}-y_{[-1]}^{2}}{y^{1}-2y_{[-1]}^{1}+y_{[-2]}^{1}-1}\\
 & \hspace{3.5cm}+\frac{y_{[-1]}^{2}-y_{[-2]}^{2}}{y_{[-1]}^{1}-2y_{[-2]}^{1}+y_{[-3]}^{1}-1}\,,
\end{aligned}
\]
where the maximal order of the backward-shifts does indeed not exceed
the bound $\bar{k}-1=3$. With the computationally favorable approach
for computing a flat output according to Algorithm~\ref{alg:flat_output_codistribution}
and Theorem~\ref{thm:flat_output_codistribution}, the nontrivial
codistributions
\[
\begin{aligned}Y_{3} & =\mathrm{span}\{\mathrm{d}x^{1}+\mathrm{d}x^{4}+\mathrm{d}u^{1}\}\\
Y_{2} & =\mathrm{span}\{(2-u^{1})\mathrm{d}x^{2}+\mathrm{d}x^{3}+u^{2}\mathrm{d}x^{4}-(x^{2}+u^{2})\mathrm{d}u^{1}\\
 & \hspace{4.7cm}+(1+x^{4}-u^{1})\mathrm{d}u^{2}\}
\end{aligned}
\]
are obtained, and it can be verified that they are spanned just by
the differentials of the components of the above flat output. 

\subsection{Quadrotor}

Next, let us consider the discretized model of a quadrotor
\begin{equation}
\begin{aligned}x^{1,+} & =x^{1}+T_{s}x^{5}+T_{s}^{2}a_{1} & x^{7,+} & =x^{7}+T_{s}u^{1}\\
x^{2,+} & =x^{2}+T_{s}x^{6}+T_{s}^{2}a_{2} & x^{8,+} & =x^{8}+T_{s}u^{2}\\
x^{3,+} & =x^{3}+T_{s}x^{7}+T_{s}^{2}u^{1} & x^{9,+} & =x^{9}+T_{s}x^{11}+T_{s}^{2}u^{3}\\
x^{4,+} & =x^{4}+T_{s}x^{8}+T_{s}^{2}u^{2} & x^{10,+} & =x^{10}+T_{s}x^{12}+T_{s}^{2}u^{4}\\
x^{5,+} & =x^{5}+T_{s}a_{1} & x^{11,+} & =x^{11}+T_{s}u^{3}\\
x^{6,+} & =x^{6}+T_{s}a_{2} & x^{12,+} & =x^{12}+T_{s}u^{4}
\end{aligned}
\label{eq:quadrotor_sys}
\end{equation}
with the abbreviations
\[
\begin{aligned}a_{1} & =(g+u^{1})(\sin(f^{4})\tan(f^{9})\sec(f^{10})\\
 & \hspace{4.7cm}+\cos(f^{4})\tan(f^{10}))\\
a_{2} & =(g+u^{1})(\sin(f^{4})\tan(f^{10})\\
 & \hspace{3.5cm}-\cos(f^{4})\tan(f^{9})\sec(f^{10}))
\end{aligned}
\]
and sampling time $T_{s}>0$ from \cite{SchrotshamerKolarSchoberl:2026-3}.
The system (\ref{eq:quadrotor_sys}) is derived from the continuous-time
model, which is also considered e.g. in \cite{MellingerKumar:2011}
and \cite{GreeffSchoellig:2022}, by an implicit Euler discretization
combined with a prior state transformation. It has equilibria $x_{0}=(x_{0}^{1},x_{0}^{2},x_{0}^{3},x_{0}^{4},0,0,0,0,0,0,0,0)$
with $x_{0}^{1},x_{0}^{2},x_{0}^{3},x_{0}^{4}\in\mathbb{R}$ and $u_{0}=(0,0,0,0)$,
and is neither static feedback linearizable nor forward-flat. In the
following, we compute again the sequence (\ref{eq:sequence}) to show
that it is backward-flat. For $k=1$ we have $P_{1}=\mathrm{span}\{\mathrm{d}f\}$
and
\begin{multline*}
P_{1}\cap\mathrm{span}\{\mathrm{d}x\}=\mathrm{span}\{\mathrm{d}x^{1},\mathrm{d}x^{2},\mathrm{d}x^{3},\mathrm{d}x^{4},\\
\mathrm{d}x^{5}-\tfrac{a_{1}}{g+u^{1}}\mathrm{d}x^{7},\mathrm{d}x^{6}-\tfrac{a_{2}}{g+u^{1}}\mathrm{d}x^{7},\mathrm{d}x^{9},\mathrm{d}x^{10}\}\,,
\end{multline*}
which is not invariant w.r.t. $\mathrm{span}\{\partial_{u}\}$. Adding
the 1-form $\mathrm{d}x^{7}$ results in an invariant codistribution
\[
P_{2}^{-}=\mathrm{span}\{\mathrm{d}x^{1},\mathrm{d}x^{2},\mathrm{d}x^{3},\mathrm{d}x^{4},\mathrm{d}x^{5},\mathrm{d}x^{6},\mathrm{d}x^{7},\mathrm{d}x^{9},\mathrm{d}x^{10}\}\,,
\]
and with a forward-shift, the second codistribution of the sequence
follows as
\[
P_{2}=\mathrm{span}\{\mathrm{d}f^{1},\mathrm{d}f^{2},\mathrm{d}f^{3},\mathrm{d}f^{4},\mathrm{d}f^{5},\mathrm{d}f^{6},\mathrm{d}f^{7},\mathrm{d}f^{9},\mathrm{d}f^{10}\}\,.
\]
For $k=2$, the intersection yields
\begin{multline*}
P_{2}\cap\mathrm{span}\{\mathrm{d}x\}=\mathrm{span}\{\mathrm{d}x^{1},\mathrm{d}x^{2},\mathrm{d}x^{3},\\
\mathrm{d}x^{5}-\tfrac{a_{1}}{g+u^{1}}\mathrm{d}x^{7},\mathrm{d}x^{6}-\tfrac{a_{2}}{g+u^{1}}\mathrm{d}x^{7}\}\,,
\end{multline*}
which is again not invariant w.r.t. $\mathrm{span}\{\partial_{u}\}$.
However, adding again the 1-form $\mathrm{d}x^{7}$ as before results
already in an invariant codistribution
\[
P_{3}^{-}=\mathrm{span}\{\mathrm{d}x^{1},\mathrm{d}x^{2},\mathrm{d}x^{3},\mathrm{d}x^{5},\mathrm{d}x^{6},\mathrm{d}x^{7}\}\,,
\]
and a forward-shift yields the third codistribution of the sequence
as
\[
P_{3}=\mathrm{span}\{\mathrm{d}f^{1},\mathrm{d}f^{2},\mathrm{d}f^{3},\mathrm{d}f^{5},\mathrm{d}f^{6},\mathrm{d}f^{7}\}\,.
\]
For $k=3$, the intersection results in
\[
P_{3}\cap\mathrm{span}\{\mathrm{d}x\}=\mathrm{span}\{\mathrm{d}x^{1},\mathrm{d}x^{2},\mathrm{d}x^{3}\}\,,
\]
which is already invariant w.r.t. $\mathrm{span}\{\partial_{u}\}$.
Thus, $P_{4}^{-}=P_{3}\cap\mathrm{span}\{\mathrm{d}x\}$, and with
a forward-shift we get the fourth codistribution
\[
P_{4}=\mathrm{span}\{\mathrm{d}f^{1},\mathrm{d}f^{2},\mathrm{d}f^{3}\}\,.
\]
Finally, for $k=4$ the intersection yields $P_{4}\cap\mathrm{span}\{\mathrm{d}x\}=0$,
and consequently also $P_{5}^{-}=0$ as well as $P_{5}=0$. Thus,
the sequence (\ref{eq:sequence}) terminates with zero, and according
to Theorem \ref{thm:test_backward_flatness} the system (\ref{eq:quadrotor_sys})
is backward-flat. Applying Algorithm~\ref{alg:flat_output_codistribution}
yields the nontrivial codistributions
\[
\begin{aligned}Y_{4} & =\mathrm{span}\{\mathrm{d}f^{1},\mathrm{d}f^{2},\mathrm{d}f^{3}\}\\
Y_{2} & =\mathrm{span}\{\mathrm{d}f^{4}\}\,,
\end{aligned}
\]
and because of Theorem~\ref{thm:flat_output_codistribution}, a backward-flat
output is given by $y=(f^{1},f^{2},f^{3},f^{4})$. It should also
be noted that the particular form of the flat output, consisting of
components of the right-hand side $f$ of the original system equations
(\ref{eq:quadrotor_sys}) only, is due to the applied flatness-preserving
discretization scheme, which includes a transformation of the continuous-time
system into a structurally flat triangular form. Since this triangular
form is preserved by the implicit Euler discretization, also all codistributions
$P_{5}\subset P_{4}\subset P_{3}\subset P_{2}\subset P_{1}$ can be
written with bases consisting of suitable selections of the differentials
$\mathrm{d}f$ alone. The corresponding parameterization (\ref{eq:backward-flat_param})
of the state- and input variables has the form
\[
\begin{aligned}x & =F_{x}(y_{[-4,-1]}^{1},y_{[-4,-1]}^{2},y_{[-4,-1]}^{3},y_{[-2,-1]}^{4})\\
u & =F_{u}(y_{[-4,0]}^{1},y_{[-4,0]}^{2},y_{[-4,0]}^{3},y_{[-2,0]}^{4})\,,
\end{aligned}
\]
where the maximal order of the backward-shifts does again not exceed
the bound $\bar{k}-1=4$.

\section{\protect\label{sec:Conclusion}Conclusion}

We have derived a computationally efficient test for backward-flatness
based on a unique sequence of integrable codistributions (\ref{eq:sequence}),
which is the counterpart of the forward-flatness conditions proposed
in \cite{KolarSchrotshamerSchoberl:2025}. The sequence (\ref{eq:sequence})
is related to the existence of repeated system decompositions (\ref{eq:basic_decomposition_backward-flat}),
which, as we have shown, always exist for backward-flat systems, and
where the complete system is backward-flat if and only if the subsystem
(\ref{eq:decomposition_subsystem}) is backward-flat. Thus, the underlying
idea of the test is to reduce the question whether the original system
is backward-flat to the question whether subsystems of gradually decreasing
dimension are backward-flat. Since the dimension of the last codistribution
$P_{\bar{k}}$ of the sequence corresponds to the dimension of a final
subsystem (\ref{eq:decomposition_subsystem}) for which no further
decomposition exists, a system (\ref{eq:sys}) is backward-flat if
and only if the sequence terminates with zero. Compared to the indirect
approach of \cite{SchrotshamerKolarSchoberl:2026-2}, where the backward-flatness
of a system (\ref{eq:sys}) is checked by applying the existing forward-flatness
conditions to a certain associated system, the proposed direct approach
is preferable not only from a conceptual but also from a computational
point of view. Whereas determining the associated system of \cite{SchrotshamerKolarSchoberl:2026-2}
requires an application of the inverse function theorem, which does
not guarantee the existence of a closed-form solution, the calculation
of the proposed sequence requires only a repeated intersection of
codistributions, computation of Lie derivatives, and application of
the forward-shift operator. Thus, it allows to check the existence
of a backward-flat output in a computationally straightforward way
that is well suited for an implementation in a computer algebra program.
Furthermore, we have shown that a backward-flat output (\ref{eq:backward-flat_output})
which is obtained from the proposed sequence is of the form $y=\varphi(x,u)$,
and that the length of the sequence determines a bound for the maximal
order of the backward-shifts in the parameterization (\ref{eq:backward-flat_param})
of the system variables. Finally, we have proposed a method for the
calculation of such a backward-flat output, which requires instead
of an application of the Frobenius theorem to the whole sequence (\ref{eq:sequence})
only an application to selected codistributions of the sequence. In
the simplest case, the Frobenius theorem has to be applied only to
the last nontrivial codistribution $P_{\bar{k}-1}$. Future research
will address the general flatness problem according to Definition
\ref{def:flatness}.

\begin{ack}                               
This research was funded in whole, or in part, by the Austrian Science Fund (FWF) P36473. For the purpose of open access, the author has applied a CC BY public copyright licence to any Author Accepted Manuscript version arising from this submission.
\end{ack}

\appendix

\section{Appendix}

\subsection{Proof of Theorem \ref{thm:relation_sequence_decomposition}}

\emph{Necessity:} The necessity of $\dim(P_{2})<\dim(P_{1})$ can
be proven by showing that for a system of the form (\ref{eq:basic_decomposition_backward-flat})
with $P_{1}=\mathrm{span}\{\mathrm{d}\bar{\theta}_{1},\mathrm{d}\bar{\theta}_{2}\}$
the condition $P_{2}\subset\mathrm{span}\{\mathrm{d}\bar{\theta}_{2}\}$
holds.\footnote{Note that $P_{2}$ corresponds to a decomposition (\ref{eq:basic_decomposition_backward-flat})
with the minimal possible dimension of the subsystem (\ref{eq:decomposition_subsystem}).
Thus, besides decompositions (\ref{eq:basic_decomposition_backward-flat})
with $P_{2}=\mathrm{span}\{\mathrm{d}\bar{\theta}_{2}\}$, there may
also exist decompositions (\ref{eq:basic_decomposition_backward-flat})
with $\dim(P_{2})<\dim(\bar{\theta}_{2})$.} First, recall that in these coordinates besides $\mathrm{span}\{\mathrm{d}f\}=\mathrm{span}\{\mathrm{d}\bar{\theta}\}$
we have $\mathrm{span}\{\mathrm{d}x\}=\mathrm{span}\{\mathrm{d}\psi_{\bar{x}}\}$
and $\mathrm{span}\{\partial_{u}\}=\mathrm{span}\{\mathrm{d}\psi_{\bar{x}}\}^{\perp}$.
With the rank condition $\mathrm{rank}(\partial_{\bar{\zeta}_{1}}\psi_{\bar{x}_{1}})=\dim(\bar{\theta}_{1})$
and the functions $\psi_{\bar{x}_{2}}$ being independent of $\bar{\zeta}_{1}$,
it follows immediately that all linear combinations of the differentials
$\mathrm{d}\psi_{\bar{x}_{1}},\mathrm{d}\psi_{\bar{x}_{2}}$ which
are contained in $P_{1}=\mathrm{span}\{\mathrm{d}\bar{\theta}_{1},\mathrm{d}\bar{\theta}_{2}\}$,
i.e., where the differentials $\mathrm{d}\bar{\zeta}_{1}$ and $\mathrm{d}\bar{\zeta}_{2}$
cancel out, must be linear combinations of the differentials $\mathrm{d}\psi_{\bar{x}_{2}}$
alone. Thus, a system of the form (\ref{eq:basic_decomposition_backward-flat})
meets
\[
P_{1}\cap\mathrm{span}\{\mathrm{d}\psi_{\bar{x}}\}=P_{1}\cap\mathrm{span}\{\mathrm{d}\psi_{\bar{x}_{2}}\}\subset\mathrm{span}\{\mathrm{d}\psi_{\bar{x}_{2}}\}\,.
\]
Since the codistribution $\mathrm{span}\{\mathrm{d}\psi_{\bar{x}_{2}}\}$
contains the intersection $P_{1}\cap\mathrm{span}\{\mathrm{d}\psi_{\bar{x}}\}$
and is invariant w.r.t. the distribution $\mathrm{span}\{\partial_{u}\}=\mathrm{span}\{\mathrm{d}\psi_{\bar{x}}\}^{\perp}$,
it must also contain $P_{2}^{-}$, which is by definition the smallest
codistribution with these properties. A forward-shift of the relation
$P_{2}^{-}\subset\mathrm{span}\{\mathrm{d}\psi_{\bar{x}_{2}}\}$ finally
yields $P_{2}\subset\mathrm{span}\{\mathrm{d}\bar{\theta}_{2}\}$,
which shows that $\dim(P_{2})\leq\dim(\bar{\theta}_{2})<n=\dim(P_{1})$
and completes the necessity part of the proof.\\
\emph{Sufficiency:} Starting with a system representation (\ref{eq:sys_backward-}),
for the sufficiency part of the proof it has to be shown that the
condition $\dim(P_{2})<\dim(P_{1})$ allows to derive a coordinate
transformation (\ref{eq:decomposition_coord_transformation}) that
achieves the decomposition (\ref{eq:basic_decomposition_backward-flat}).
First, since $P_{2}$ is integrable and in coordinates $(\theta,\zeta)$
we have $P_{2}\subset\mathrm{span}\{\mathrm{d}\theta\}$, there exists
a transformation (\ref{eq:decomposition_state_transformation}) of
the variables $\theta$ with
\[
\dim(\bar{\theta}_{1})=\dim(P_{1})-\dim(P_{2})\geq1
\]
such that $P_{2}=\mathrm{span}\{\mathrm{d}\bar{\theta}_{2}\}$. For
the resulting system\begin{subequations}\label{eq:P2_straightened_out_sys}
\begin{align}
\psi_{\bar{x}_{1}}(\bar{\theta}_{1},\bar{\theta}_{2},\zeta) & =\bar{\theta}_{1}^{-}\label{eq:P2_straightened_out_feedback}\\
\psi_{\bar{x}_{2}}(\bar{\theta}_{1},\bar{\theta}_{2},\zeta) & =\bar{\theta}_{2}^{-}\,,\label{eq:P2_straightened_out_subsys}
\end{align}
\end{subequations}there exists a further transformation (\ref{eq:decompostion_input_transformation})
of the variables $\zeta$ with $\dim(\bar{\zeta}_{2})=\mathrm{rank}(\partial_{\zeta}\psi_{\bar{x}_{2}})$
such that $\dim(\bar{\zeta}_{2})$ equations of the subsystem (\ref{eq:P2_straightened_out_subsys})
are simplified to the form $\bar{\zeta}_{2}^{i_{2}}=\bar{\theta}_{2}^{i_{2},-}$.
This can be achieved by just setting $\bar{\zeta}_{2}^{i_{2}}=\psi_{\bar{x}_{2}}^{i_{2}}(\bar{\theta}_{1},\bar{\theta}_{2},\zeta)$.
After this transformation, the system (\ref{eq:P2_straightened_out_sys})
has the form (\ref{eq:basic_decomposition_backward-flat}) with $\psi_{\bar{x}_{2}}$
independent of $\bar{\zeta}_{1}$, since otherwise $\mathrm{rank}(\partial_{\bar{\zeta}}\psi_{\bar{x}_{2}})>\dim(\bar{\zeta}_{2})$,
which would be a contradiction. To complete the proof, we show by
contradiction that also the condition $\mathrm{rank}(\partial_{\bar{\zeta}_{1}}\psi_{\bar{x}_{1}})=\dim(\bar{\theta}_{1})$
indeed holds. For this purpose, assume that $\mathrm{rank}(\partial_{\bar{\zeta}_{1}}\psi_{\bar{x}_{1}})<\dim(\bar{\theta}_{1})$.
In this case, there would exist a nonzero linear combination of the
differentials $\mathrm{d}\psi_{\bar{x}_{1}}$ where all differentials
$\mathrm{d}\bar{\zeta}_{1}$ cancel out, and because of $\mathrm{rank}(\partial_{\bar{\zeta}_{2}}\psi_{\bar{x}_{2}})=\dim(\bar{\zeta}_{2})$,
the differentials $\mathrm{d}\bar{\zeta}_{2}$ of this linear combination
could be canceled out by a further linear combination with the differentials
$\mathrm{d}\psi_{\bar{x}_{2}}$. Thus, there would exist a linear
combination $\omega$ of the differentials $\mathrm{d}\psi_{\bar{x}_{1}}$
and $\mathrm{d}\psi_{\bar{x}_{2}}$ which is contained in $P_{1}=\mathrm{span}\{\mathrm{d}\bar{\theta}\}$
and involves at least one of the differentials $\mathrm{d}\psi_{\bar{x}_{1}}$,
i.e., $\omega\in P_{1}\cap\mathrm{span}\{\mathrm{d}\psi_{\bar{x}}\}$
but $\omega\notin\mathrm{span}\{\mathrm{d}\psi_{\bar{x}_{2}}\}$.
On the other hand, with $P_{2}=\mathrm{span}\{\mathrm{d}\bar{\theta}_{2}\}$
according to the above coordinate transformation, the codistribution
$P_{2}^{-}$ of Step 2 of Algorithm \ref{alg:definition_sequence}
is given by $P_{2}^{-}=\mathrm{span}\{\mathrm{d}\psi_{\bar{x}_{2}}\}$,
and the definition of $P_{2}^{-}$ implies $P_{1}\cap\mathrm{span}\{\mathrm{d}\psi_{\bar{x}}\}\subset\mathrm{span}\{\mathrm{d}\psi_{\bar{x}_{2}}\}$.
Thus, such a 1-form $\omega$ cannot exist.

\subsection{Proof of Lemma \ref{lem:sequence_subsystem}}

Since the subsystem (\ref{eq:decomposition_subsystem}) meets $P_{1}^{\prime}=\mathrm{span}\{\mathrm{d}\bar{\theta}_{2}\}$,
it is straightforward to observe that for $k=1$ the condition $P_{1}^{\prime}=P_{2}$
indeed holds. For $k>1$, we show by induction that a further computation
of the sequence according to Algorithm \ref{alg:definition_sequence}
on a smaller-dimensional manifold with coordinates $(\bar{\theta}_{1},\bar{\theta}_{2},\bar{\zeta}_{2})$
and $\mathrm{d}\psi_{\bar{x}_{2}}$ yields the same result as a computation
on the original manifold with the additional coordinates $\bar{\zeta}_{1}$
and $\mathrm{d}\psi_{\bar{x}}$. With the assumption $P_{k-1}^{\prime}=P_{k}$,
the intersection of Step 1 of Algorithm \ref{alg:definition_sequence}
yields the same result in both cases. Because of $\mathrm{rank}(\partial_{\bar{\zeta}_{1}}\psi_{\bar{x}_{1}})=\dim(\bar{\theta}_{1})$
and the fact that the functions $\psi_{\bar{x}_{2}}$ are independent
of $\bar{\zeta}_{1}$, the differentials $\mathrm{d}\psi_{\bar{x}_{1}}$
cannot be used to construct linear combinations that are contained
in a codistribution $P_{k}\subset\mathrm{\mathrm{span}}\{\mathrm{d}\bar{\theta}\}$
anyway, and hence $P_{k-1}^{\prime}\cap\mathrm{\mathrm{span}}\{\mathrm{d}\psi_{\bar{x}_{2}}\}=P_{k}\cap\mathrm{\mathrm{span}}\{\mathrm{d}\psi_{\bar{x}}\}$.
Regarding Step 2, recall that because of the rank condition $\mathrm{rank}(\partial_{\bar{\zeta}_{1}}\psi_{\bar{x}_{1}})=\dim(\bar{\theta}_{1})$,
the transformation (\ref{eq:decompostion_input_transformation}) can
always be chosen in such a way that with $\bar{\zeta}_{1}=(\hat{\zeta}_{1},\tilde{\zeta}_{1})$,
where $\tilde{\zeta}_{1}$ may possibly be empty, the equations (\ref{eq:decomposition_feedback})
are reduced to the form $\hat{\zeta}_{1}^{i_{1}}=\bar{\theta}_{1}^{i_{1},-}$,
$i_{1}=1,\ldots,\dim(\bar{\theta}_{1})$. In such coordinates, it
can be observed that compared to the distribution $\mathrm{\mathrm{span}}\{\mathrm{d}\psi_{\bar{x}_{2}}\}^{\perp}$
on the manifold with coordinates $(\bar{\theta}_{1},\bar{\theta}_{2},\bar{\zeta}_{2})$,
the distribution $\mathrm{\mathrm{span}}\{\mathrm{d}\psi_{\bar{x}}\}^{\perp}$
on the manifold with coordinates $(\bar{\theta}_{1},\bar{\theta}_{2},\bar{\zeta}_{1},\bar{\zeta}_{2})$
may be larger, since it contains the additional vector fields $\partial_{\tilde{\zeta}_{1}}$
corresponding to the redundant variables $\tilde{\zeta}_{1}$ (if
they are non-empty). However, since the intersected codistribution
$P_{k}\cap\mathrm{\mathrm{span}}\{\mathrm{d}\psi_{\bar{x}}\}$ is
invariant w.r.t. the vector fields $\partial_{\tilde{\zeta}_{1}}$
anyway, Step 2 also yields the same result in both cases, i.e., $P_{k}^{\prime-}=P_{k+1}^{-}$.
Finally, since Step 3 consists only in a forward-shift, indeed $P_{k}^{\prime}=P_{k+1}$.

\vfill

\bibliographystyle{plain}        
\bibliography{Bibliography}



\end{document}